\documentclass[11pt]{amsart}
\usepackage[margin=28mm]{geometry}
\usepackage{amsmath,amssymb,amsthm,mathtools, color}
\usepackage[T1]{fontenc}
\usepackage{lmodern,microtype,enumitem}
\usepackage[hidelinks]{hyperref}

\numberwithin{equation}{section}

\newtheorem{theorem}{Theorem}[section]
\newtheorem{corollary}[theorem]{Corollary}
\newtheorem{proposition}[theorem]{Proposition}
\newtheorem{lemma}[theorem]{Lemma}
\newtheorem*{theoremA}{Theorem A}
\theoremstyle{definition}
\newtheorem{definition}[theorem]{Definition}
\newtheorem{setting}[theorem]{Setting}
\theoremstyle{remark}
\newtheorem{remark}[theorem]{Remark}

\newcommand{\Ric}{\operatorname{Ric}}
\newcommand{\Rm}{\operatorname{Rm}}
\newcommand{\tr}{\operatorname{tr}}
\newcommand{\diver}{\operatorname{div}}
\newcommand{\supp}{\operatorname{supp}}
\newcommand{\diag}{\operatorname{diag}}

\newcommand{\R}{\mathbb R}
\newcommand{\one}{\mathbf 1}

\def\Xint#1{\mathchoice{\XXint\displaystyle\textstyle{#1}}{\XXint\textstyle\scriptstyle{#1}}{\XXint\scriptstyle\scriptscriptstyle{#1}}{\XXint\scriptscriptstyle\scriptscriptstyle{#1}}\!\int}
\def\XXint#1#2#3{{\setbox0=\hbox{$#1{#2#3}{\int}$}\vcenter{\hbox{$#2#3$}}\kern-.5\wd0}}
\newcommand{\fint}{\Xint-}

\title{The noncollapsing Yau conjecture in dimension three}
\author{Ziyang Qin}
\address{Department of Mathematics, Cornell University, Ithaca, New York, 14853, United States}
\email{zq38@cornell.edu}
\date{}

\begin{document}
\begin{abstract}
We prove that on every smooth complete Riemannian three-manifold with
$\Ric_g\ge-\lambda g$ ($\lambda\ge0$) and $|B_1(o)|_g\ge v>0$, the $L^1$
average of $|\Ric_g|_g$ on $B_1(o)$ is bounded by a finite constant depending
only on $\lambda$ and $v$. The proof uses a local Ricci flow and shows that the integral of the scalar
curvature against a fixed cutoff function cannot drop from a large value to a
bounded one in a short time.
\end{abstract}
\maketitle

\section{Introduction}\label{sec:intro}

Let $(M^n,g)$ ($n\ge2$) be a smooth complete Riemannian $n$-manifold, $o\in
M$, and $r>0$. Write $B_r(o)$ for the open $r$-ball, $dV_g$ and $|V|_g$ for
volume, and $\fint_V f\,dV_g=|V|_g^{-1}\int_V f\,dV_g$ ($0<|V|_g<\infty$).
Write $|\cdot|_g$ for the Hilbert--Schmidt norm, $\Rm_g$ and $\Ric_g$ for the
Riemann and Ricci tensors, and $R_g=\tr_g\Ric_g$. Throughout, unnamed
constants $C>0$ are universal unless subscripted or otherwise stated, and
small positive constants are written $C^{-1}$.

Under the two-sided bound $|\Ric_g|_g\le n-1$, quantitative stratification
bounds $L^q$ averages of $\Rm_g$. Cheeger and Naber first proved such a bound on
$B_{1/2}(o)$, for $0<q<1$ and Einstein metrics whose unit balls all have
volume at least $v_0>0$ times the hyperbolic-$(-1)$ value
\cite[Corollary~1.26]{CN13}. Without the Einstein condition, assuming only
$|B_1(o)|_g>v>0$, they obtained $0<q<2$ and $(n,q)=(4,2)$ on $B_1(o)$
\cite[Theorems~1.8 and~1.13]{CN15}. Jiang and Naber proved the case $q=2$ in
all dimensions under the same hypotheses \cite[Theorem~1.6]{JN21}. With only
the lower bound $\Ric_g\ge-(n-1)g$, singularities of noncollapsed limits
occur in codimension two. Under the all-centers volume condition above,
Cheeger and Naber proved tube bounds for the quantitative singular strata of
such limits \cite[Theorem~1.10 and Remark~1.12, (1.13)]{CN13}. Cheeger, Jiang
and Naber proved $(n-2)$-dimensional Minkowski estimates and rectifiability
for the quantitative singular strata of noncollapsed limits
\cite[Theorems~1.7 and~1.9]{CJN}, and showed that at $\mathcal H^{n-2}$-a.e.\
point the tangent cone is unique and equals $\R^{n-2}\times C(S^1_\alpha)$,
where $C(S^1_\alpha)$ is the metric cone over a circle of radius
$\alpha\in(0,1]$ \cite[Theorem~1.15]{CJN}.

Without a noncollapsing assumption, a lower Ricci bound does not control scalar-curvature
integrals for $n=3$. Hao and Zhu \cite[Theorem~1.1 and Proposition~1.3]{HZ}
and Xu \cite[Theorem~1.1 and Proposition~4.3]{Xu} constructed complete metrics
on $\R^3$ with $\Ric_g>0$, zero asymptotic volume ratio, and
$\limsup_{r\to\infty}r^{-1}\int_{B_r(o)}R_g\,dV_g=\infty$. For $g'=r^{-2}g$,
$\int_{B_1(o)}R_{g'}\,dV_{g'}=r^{-1}\int_{B_r(o)}R_g\,dV_g$ and
$|B_1(o)|_{g'}\to0$. There Xu also gave collapsing metrics on $S^3$ with
$\Ric_g>0$, diameter $<1/2$, and $\int_{S^3}R_g\,dV_g\to\infty$. The diameter
bound gives $B_1(o)=S^3$. These examples refute \cite[Conjecture~3.5]{Naber}.

With noncollapsing ($n\ge2$, $\lambda\ge0$, $v>0$), for $0<s<1$ Jiang--Naber's
estimate gives $\fint_{B_1(o)}|\Ric_g|_g^s\,dV_g\le C(n,\lambda,v,s)$ when
$\Ric_g\ge-\lambda g$ and $|B_1(o)|_g\ge v$. This is stated with strict
inequalities in \cite[Theorem~2.17]{Naber} and proved in an equivalent
real-parameter
formulation in \cite[Theorems~1.7 and~5.15]{CM}. At $s=1$, Naber posed the
noncollapsing Yau conjecture \cite[Conjecture~2.18]{Naber}: for complete
$(M^n,g)$ with $\Ric_g\ge-\lambda g$ and $|B_1(o)|_g>v>0$,
$\fint_{B_1(o)}R_g\,dV_g<C(n,\lambda,v)$. For a unit ball $B_1(o)$ in a
polarized K\"ahler manifold $(M^d,L,\omega)$ ($n=2d\ge2$) with
$\Ric(\omega)>-\omega$ and $\operatorname{vol}(B_1(o))>v>0$, Liu and
Sz\'ekelyhidi proved $\int_{B_1(o)}S_\omega<C(d,v)$ for the K\"ahler scalar
curvature $S_\omega$ of $\omega$ \cite[Proposition~1.1]{LS}. Without
polarization, Jiang and Liu proved $\int_{B_1(o)}|\Ric_g|_g\,dV_g\le C(n,v)$
on complete K\"ahler $n$-manifolds with $\Ric_g\ge-(n-1)g$ and $|B_1(o)|_g\ge
v>0$ \cite[Theorem~1.1]{JL}.

It is natural to ask whether this $L^1$ bound holds without K\"ahler condition.

\begin{theoremA}
For every $\lambda\ge0$ and $v>0$ there is $C(\lambda,v)<\infty$ such that if
$(M^3,g)$ is a smooth complete Riemannian $3$-manifold, $o\in M$,
$\Ric_g\ge-\lambda g$, and $|B_1(o)|_g\ge v$, then
\[
 \fint_{B_1(o)}|\Ric_g|_g\,dV_g\le C(\lambda,v).
\]
\end{theoremA}

\begin{remark}\label{rem:conjecture}
Theorem~A is the $n=3$ case of \cite[Conjecture~2.18]{Naber}. Write $R^p{}_q=g^{pr}(\Ric_g)_{rq}$ and
$I=(\delta^p{}_q)$. Since $R_g\le\sqrt3|\Ric_g|_g$, Theorem~A yields the
strict scalar bound with constant $\sqrt3\,C(\lambda,v)+1$. Also,
$R^p{}_q+\lambda\,\delta^p{}_q\ge0$ ($\lambda\ge0$) implies $|\Ric_g|_g\le
R_g+(3+\sqrt3)\lambda$. Applying \cite[Conjecture~2.18]{Naber}
with volume lower bound $v/2$ (since $|B_1(o)|_g\ge v>v/2$) gives
Theorem~A.
\end{remark}

\begin{remark}\label{rem:prior}
The subcritical bound \cite[Theorem~1.7]{CM} depends on $s<1$ and does not reach
$s=1$. Petrunin proved $\int_{B_r(o)}R_g\,dV_g\le C(n,r)$ on complete
$n$-manifolds of sectional curvature $\ge-1$ \cite[Theorem~1.1 and
Corollary~1.3]{Pet}. 
Whereas Jiang and Liu combine \cite[Theorem~2.12]{CJN} with K\"ahler
identities \cite[Theorem~1.1]{JL}, we use the local Ricci flow of McLeod and
Topping \cite[Theorem~1.2]{MT}.
\end{remark}

Our proof relies on Hamilton's analysis of Ricci flow in dimension three. Hamilton introduced the flow to prove that every compact three-manifold with positive Ricci curvature admits a metric of constant positive curvature \cite[Main Theorem~1.1]{Ham82}. In dimension three the Ricci tensor determines the Riemann tensor, and under the flow it satisfies a heat equation whose reaction term is quadratic in the Ricci tensor \cite[Theorems~8.1 and~8.4]{Ham82}. This reaction term vanishes on the Ricci tensors of $S^3$ and $S^2\times S^1$ \cite[Theorem~8.3]{Ham82}. Hamilton observed from $S^2\times S^1$ that the positive Ricci curvature condition cannot be weakened to nonnegative in his theorem \cite[\S1]{Ham82}.

Assume, for the sake of contradiction, that Theorem~A is wrong. We rescale balls
where the radius-normalized $|\Ric|$-integral reaches $P_j\to\infty$ to obtain,
by Lemma~\ref{lem:flows}, local Ricci flows on $[0,1]$ with $\Ric\ge-k_jg$
($k=k_j\downarrow0$) and $m=R+3k\ge0$. For a time-independent cutoff
$0\le\chi\le1$ equal to $1$ on the initial unit ball, supported in a fixed
larger ball, and with $|\Delta_t\chi|\le C_{\lambda,v}t^{-1/2}$, the integral of
$\chi m/P_j$ is $\ge1$ at $t=0$ and tends to $0$ at each fixed $0<t\le1$.
{Over $[0,h]$ ($0<h\le1$), the cutoff term changes this integral by at most
$C_{\lambda,v}\sqrt h$; the reaction $mR-2|\Ric|^2$ gives the rest of the
change. Let $0\le\lambda_1\le\lambda_2\le\lambda_3$ be the eigenvalues of
$R^p{}_q+k\,\delta^p{}_q$ and $e=\lambda_3-\lambda_2$. The reaction equals
$2m\lambda_1-3\lambda_1^2-e^2+km-6k^2$, so it suffices to show that
$m\lambda_1$ and $\lambda_1^2+e^2$ have spacetime integrals $o(P_j)$ on fixed
initial balls.}

{Where $tm$ is large, $m\lambda_1\le C_{\lambda,v}\lambda_1/t$. For short times, $tm$ is
small at the center of every $(2,\epsilon)$-symmetric initial ball
\cite[Definition~1.3 and Remark~1.4]{CJN}. By the neck decomposition
\cite[Theorem~2.12]{CJN}, points with large $tm$ therefore lie near curves at
early times. On this set, heat comparison and the variation of curve length
bound the integral of $\lambda_1/t$ independently of $j$; at later times,
volume bounds suffice. Where $tm$ is small, slab comparison with homogeneous tensor heat
solutions and Euclidean limits bounds a sum of Hessian, divergence, and trace
terms from below. Where the trace-normalized Ricci tensor is close to that of
Hamilton's example $S^2\times S^1$ \cite[\S1 and Theorem~8.3]{Ham82} and where
it is not, we apply this bound to different test endomorphisms built from
$R\,\delta^p{}_q-2R^p{}_q$, which is divergence-free by the contracted Bianchi
identity. Together with the bound where $tm$ is large, this shows that the
integral of $m\lambda_1$ is $o(P_j)$. Then $3\lambda_1^2\le m\lambda_1$ and the
heat inequality for the least eigenvalue give the same for $\lambda_1^2$ and
$e^2$, and integrating the time derivative of $P_j^{-1}\int\chi m\,dV_t$ over
$[0,h]$ yields $1\le C_{\lambda,v}\sqrt h$, impossible for small $h>0$.}

{Section~\ref{sec:flows} constructs the local flows and proves the comparison
estimates used throughout. With them, Section~\ref{sec:large} bounds the
integral of $\lambda_1/t$ over the large-curvature region
(Proposition~\ref{prop:large-curv}), and Section~\ref{sec:caloric} proves the
slab comparison (Proposition~\ref{prop:caloric}). Section~\ref{sec:proof}
combines the two propositions to prove Theorem~A.}

{\subsection*{Use of AI}
The proof of Theorem~A was found by the AI model GPT 6.2 Astra. AI models were
also used in drafting and reviewing this paper.}

\section{Scale selection, local Ricci flows, and comparison estimates}\label{sec:flows}

{Since $|B_1(o)|_g\ge v>0$, Theorem~A reduces to bounding
$\int_{B_1(o)}|\Ric_g|_g\,dV_g$ in terms of $\lambda$ and $v$.} Let $g_j(t)$ be
a smooth family of metrics on $U_j$ whose initial metric extends to a smooth
complete metric on $M_j\supset U_j$. We write $B_t(x,r)$, $d_t$, $R(t)$,
$dV_t$, and $|\cdot|_t$ (norm or volume) with respect to $(M_j,g_j(0))$ at
$t=0$ and to the intrinsic length metric on $(U_j,g_j(t))$ at $t>0$. The same
subscripts refer to a flow $g(s)$, $g(u)$, or $g_i(u)$ named in a statement.
We reserve $B_r(o)$ for balls of a specified static metric. The first lemma
constructs blow-up scales and rescaled local Ricci flows without assuming
regularity of an initial limit space.

\begin{lemma}\label{lem:flows}
Suppose that for some $\lambda\ge0$ and $v>0$, the integral
$\int_{B_1(o)}|\Ric_g|_g\,dV_g$ is unbounded on the class of smooth complete
pointed Riemannian three-manifolds $(M^3,g,o)$ with $\Ric_g\ge-\lambda g$ and
$|B_1(o)|_g\ge v$. Then there exist smooth pointed
local three-dimensional Ricci flows $(U_j,g_j(t),x_j)$ for $0\le t\le1$ and
constants $P_j\to\infty$, $k_j\downarrow0$, and $A=A(\lambda,v)\ge1$ with the
following properties:
\begin{enumerate}[label=\textup{(\roman*)}]
\item Each initial metric $g_j(0)$ on $U_j$ extends to a smooth complete
Riemannian metric on a three-manifold $M_j\supset U_j$. For every fixed
$L<\infty$ and all sufficiently large $j$, $U_j$ contains a neighborhood of
the closure of the initial ball $D_L=B_0(x_j,L)$ in $(M_j,g_j(0))$.
\item On $[0,1]\times U_j$, and on the complete initial extension $(M_j,g_j(0))$
for the lower Ricci bound at $t=0$,
\begin{equation}\label{eq:flow-bounds}
 \Ric_{g_j(t)}\ge-k_jg_j(t),\qquad
 |\Rm|_t\le A/t\quad(0<t\le1).
\end{equation}
\item With $m=R+3k_j$, for every fixed $L<\infty$ there exists
$C_L=C_L(\lambda,v)>0$ such that for all sufficiently large $j$,
\begin{equation}\label{eq:init-mass}
 \int_{D_1}m(0)\,dV_0\ge P_j,\qquad
 \int_{D_L}m(0)\,dV_0\le C_LP_j.
\end{equation}
\item For every fixed $L<\infty$ there exists $v_L=v_L(\lambda,v)>0$ such that
for all sufficiently large $j$ depending on $L$, every ball $B_t(y,r_1)$ with
$0\le t\le1$, $y\in D_L$, and $r_1\le1$ has $|B_t(y,r_1)|_t\ge v_Lr_1^3$. Here
positive-time balls use the intrinsic length metric on
$(U_j,g_j(t))$. For fixed $L,r_0<\infty$ and all sufficiently large $j$
depending on $L$ and $r_0$, all positive-time balls of radius $\le r_0$
centered in $D_L$ lie in one initial ball that is compactly contained in $U_j$
and has radius independent of $j$.
\end{enumerate}
\end{lemma}

\begin{proof}
We choose smooth complete pointed three-manifolds $(M_j,\tilde g_j,o_j)$ with
$\Ric_{\tilde g_j}\ge-\lambda\tilde g_j$ and $|B_1(o_j)|_{\tilde g_j}\ge v$ for
which $u_j=\int_{B_1(o_j)}|\Ric_{\tilde g_j}|_{\tilde g_j}\,dV_{\tilde g_j}\to\infty$,
and put $P_j=\sqrt{u_j}\to\infty$. Write
$f_j(x)=2-d_{\tilde g_j}(x,o_j)$ on $B_2(o_j)$, and consider the pairs $(x,r)$
with $x\in B_2(o_j)$, $0<r<f_j(x)/8$, and
$\int_{B_r(x)}|\Ric_{\tilde g_j}|_{\tilde g_j}\,dV_{\tilde g_j}\ge P_jr$.
{When this class is nonempty, set $\mu_j=\inf(r/f_j(x))$ over all pairs $(x,r)$ in this class; since
$|\Ric_{\tilde g_j}|$ is bounded on $\overline{B_3(o_j)}$ for each fixed $j$
and $|B_r(x)|_{\tilde g_j}\le C_\lambda r^3$ ($r\le1$), we have $\mu_j>0$. For each fixed $r\in(0,1/8)$, relative volume comparison covers
$B_1(o_j)$ by at most $C_{\lambda,v}r^{-3}$ $r$-balls centered in $B_1(o_j)$,
so $u_j/P_j\to\infty$ implies that the classes are nonempty for large $j$ and
$\mu_j\to0$.}

{Pick $(x_j,r)$ in this class with $r/f_j(x_j)\le(1+1/j)\mu_j$ and decrease $r$
continuously to the first equality
$\int_{B_{r_j}(x_j)}|\Ric_{\tilde g_j}|_{\tilde g_j}\,dV_{\tilde g_j}=P_jr_j$;
then $r_j/f_j(x_j)\to0$, $r_j\to0$, and under $r_j^{-2}\tilde g_j$ the unit
ball at $x_j$ has $|\Ric|$-integral $P_j$. Fix $0<r_1\le1/2$. For large $j$, every $y\in D_L$ lies in $B_3(o_j)$ and
satisfies $f_j(y)\ge f_j(x_j)-Lr_j$, so $r_1r_j/f_j(y)<\mu_j$ uniformly in
$y$. By the definition of $\mu_j$, the rescaled $r_1$-ball centered at $y$ has
$|\Ric|$-integral at most $P_jr_1$, and by Bishop--Gromov comparison for
$\tilde g_j$ its initial volume lies in
$[C_{\lambda,v}^{-1}r_1^3,C_\lambda r_1^3]$. Covering $D_L$ by rescaled
$1/4$-balls bounds the initial rescaled $|\Ric|$-integral on $D_L$ by
$C_LP_j$.}

{We apply McLeod--Topping's pyramid Ricci flow \cite[Theorem~1.2]{MT} to
$(M_j,\tilde g_j,o_j)$ with parameters $\lambda+1$ and $v$ and restrict it to
$U_j=B_{\tilde g_j}(o_j,10)$. This gives a Ricci flow $\tilde g_j(t)$ on
$U_j$, $0\le t\le t_1$, with $\tilde g_j(0)=\tilde g_j$, $|\Rm|\le A/t$
($t>0$), and $\Ric\ge-\alpha\tilde g_j(t)$, where $A,\alpha,t_1$ depend only
on $(\lambda,v)$.} By \cite[Lemma~A.4]{MT} on
$B_{\tilde g_j}(o_j,9)\Subset U_j$, the growth bound for lengths of curves
from $o_j$, and relative volume comparison, there is
$t_2(\lambda,v)\in(0,t_1)$ with $3\exp(\alpha t_2)<4$ such that
$B_{\tilde g_j(t)}(y,2)\Subset B_{\tilde g_j}(o_j,9)\Subset U_j$ and
$|B_{\tilde g_j(t)}(y,r)|_{\tilde g_j(t)}\ge C_{\lambda,v}^{-1}r^3$ for
$y\in B_{\tilde g_j}(o_j,3)$, $0<r\le1$, and $0\le t\le t_2$.
Set $g_j(t)=r_j^{-2}\tilde g_j(r_j^2t)$ and
$k_j=(\alpha+2\lambda+2)r_j^2$, passing to a subsequence with $k_j\downarrow0$.
Since $r_j^2<t_2$ and $\overline{D_L}\subset B_{\tilde g_j}(o_j,3)$ for large
$j$, this gives~\textup{(i)}, \textup{(ii)}, the volume bound in~\textup{(iv)},
and \eqref{eq:init-mass} via Remark~\ref{rem:conjecture} and $|D_L|_0\le C_L$.
Let $C_1>0$ be the dimensional constant in the shrinking-balls
estimate \cite[Corollary~3.3, (3.5)]{ST}. For $y\in D_L$, $0\le t\le1$, fixed
$r_0<\infty$, and large $j$, this estimate places $B_t(y,r_0)$ inside
$B_0(y,r_0+1+C_1\sqrt A)\subset D_{L+r_0+1+C_1\sqrt
A}\Subset U_j$, as claimed in~\textup{(iv)}.
\end{proof}

We fix the notation and conventions for the contradiction sequence used
throughout the remainder of the paper.

\begin{setting}\label{set:flows}
Let $(U_j,g_j(t),x_j)$, $0\le t\le1$, together with $P_j\to\infty$,
$k_j\downarrow0$, and $A=A(\lambda,v)\ge1$, be a sequence of local Ricci flows
given by Lemma~\ref{lem:flows}, after discarding any initial indices with
$k_j>1$ or $P_j<1$. We suppress the index $j$ in $k=k_j\in(0,1]$ and
$P=P_j\ge1$, and write $m=R+3k$. For $L<\infty$ independent of $j$,
$D_L=B_0(x_j,L)$ denotes the initial open ball of radius $L$ in
$(M_j,g_j(0))$, viewed as a time-independent subset of $U_j$ for all
sufficiently large $j$. All radii, such as $L$, $L'$, and $\widehat L$, are finite and independent of $j$. On $D_L$,
$v_L=v_L(\lambda,v)>0$ denotes the volume constant of
Lemma~\ref{lem:flows}\textup{(iv)}. We write $C_L>0$ (or $C_{L'}>0$ on
$D_{L'}$) for a constant depending only on $L$ (or $L'$), $\lambda,v,A$, and
any additional subscripts. It may change from line to line and need not be
uniform as $L\to\infty$. Integrals
without a time-slice measure are taken with respect to $dV_t\,dt$, where
$dV_t=dV_{g_j(t)}$. For $t>0$, $d_t$ and $B_t(x,r)$ denote the intrinsic length
metric and open balls in $(U_j,g_j(t))$. When a ball $B_t(x,r)$ ($0\le t\le1$) is compactly contained in $U_j$, written
$B_t(x,r)\Subset U_j$, local compactness of $U_j$ and the length structure of
$d_t$ give $B_t(x,r')\Subset U_j$ for some $r'>r$, so nearly minimizing paths
from $x$ to points of $B_t(x,r)$ remain in a compact subset of $U_j$. For the neck decomposition in
Section~\ref{sec:large}, initial balls are taken in the complete extension
$(M_j,g_j(0))$.
\end{setting}

\begin{lemma}\label{lem:cutoff}
Under Setting~\ref{set:flows}, the following hold for every fixed $L<\infty$
and all sufficiently large $j$:
\begin{enumerate}[label=\textup{(\roman*)}]
\item There exists a smooth, time-independent cutoff function
$0\le\chi\le1$ on $U_j$, equal to $1$ on $D_L$ and compactly supported in
$D_{L'}$ with $L'=L+2+C_1\sqrt A$, where $C_1$ is the constant of \cite[Corollary~3.3, (3.5)]{ST} fixed in the proof of Lemma~\ref{lem:flows}, satisfying
\begin{equation}\label{eq:cutoff}
 |d\chi|_t\le C_L,\qquad |\Delta_t\chi|\le C_Lt^{-1/2}
 \qquad(0<t\le1).
\end{equation}
\item Let $V\subset D_L$ be measurable. Then $|V|_t\le\exp(3kt)|V|_0$ for
$0\le t\le1$, $\int_0^1\int_V m\,dV_t\,dt\le\exp(3)|V|_0$, and
$|D_L|_0\le C_L$. Lengths grow by at most $\exp(k(u-t))$ when
$0\le t\le u\le1$. Let $C_2>0$ be a universal constant with $|\Ric|\le C_2|\Rm|$ in dimension
three. On any interval $[t_0,t_1]\subset(0,1]$, lengths of curves in $U_j$ and
intrinsic distances $d_t$ at any two times differ by at most a factor
$(t_1/t_0)^{C_2A}$.
\item On any ball $B_t(x,r)\Subset U_j$ with $\Ric_{g_j(t)}\ge-kg_j(t)$, the
distance $d=d_t(x,\cdot)$ satisfies $\Delta_t d\le2/d+kd/3$ distributionally
on $B_t(x,r)\setminus\{x\}$, with nonpositive singular part on the cut locus.
If $r\le1$, then $|B_t(x,r)|_t\le Cr^3$.
\item On a normal ball $B_t(x,r)$ with $|\Rm|_t\le K$ ($K>0$),
if $y\in B_t(x,r)\setminus\{x\}$, $d=d_t(x,y)>0$, and $Kd^2$ is sufficiently
small, then $\nabla^2(d^2/2)=g+O(Kd^2)$ at $y$. If minimizing segments from
$x$ to $y$ lie in a ball compactly contained in $U_j$ on which $|\Rm|\le K$,
then $|\partial_t d_t(x,y)|\le CKd_t(x,y)$ wherever $t\mapsto d_t(x,y)$ is
differentiable. If $B_t(x,2r)\Subset U_j$ satisfies $|\Rm|_t\le r^{-2}$ and
$|B_t(x,r)|_t\ge v'r^3$ with $v'>0$, then $B_t(x,r/C_{v'})$ is a normal
neighborhood of $x$ for a constant $C_{v'}>1$ depending only on $v'$.
\item For each integer $i\ge0$, $|\nabla^{i}\Rm|_t\le C_{i,A}t^{-1-i/2}$
on $D_L$ for $0<t\le1$, where $C_{i,A}>0$ depends only on $i$ and $A$.
\end{enumerate}
\end{lemma}

\begin{proof}
{In~\textup{(ii)}, integrating $\partial_tg=-2\Ric\le2kg$ and
$|\Ric|\le C_2A/t$ along curves in $U_j$ gives the length and distance bounds.
Since $m\ge0$ and $k\le1$, integrating
$\partial_t(\exp(-3kt)\,dV_t)=-m\exp(-3kt)\,dV_t$ and using initial
Bishop--Gromov comparison gives the remaining bounds. In~\textup{(iii)}, take
$r'>r$ as in Setting~\ref{set:flows}. Compactness of
$\overline{B_t(x,r')}\subset U_j$ gives minimizing segments from $x$, so
Bishop--Gromov and Laplacian comparison give $|B_t(x,r)|_t\le Cr^3$ ($r\le1$)
and $\Delta_td\le2/d+kd/3$ off the cut locus.} Doubling a smooth compact domain
in $U_j$ containing $\overline{B_t(x,(r+r')/2)}$ changes neither $g_j(t)$ nor
$d$ on $B_t(x,r)$ and reduces the distributional statement to
\cite[Corollary~2.11]{MMU}.

In~\textup{(iv)}, the expansion of $\nabla^2(d^2/2)$ comes from the proof of
\cite[Theorem~4.1.2, Claim~1]{CZ}, and the bound on $\partial_td_t$ follows
from the first variation of length; $t\mapsto d_t(x,y)$ is locally Lipschitz
by~\textup{(ii)}. For the last claim, put $\tilde g=r^{-2}g_j(t)$. Since
$B_t(x,2r)\Subset U_j$, we have $B_{\tilde g}(x,1)=B_t(x,r)\Subset U_j$, where
$|\mathrm{sec}_{\tilde g}|\le1$ and $|B_{\tilde g}(x,1)|_{\tilde g}\ge v'$, so
$\operatorname{inj}_{\tilde g}(x)\ge r_{v'}>0$ by the local
Cheeger--Gromov--Taylor injectivity radius estimate
\cite[\S1, (1.1)--(1.2)]{CLF} (see also
\cite[Lemma~4.3 of arXiv:1610.07706v1]{LW}), and the Gauss lemma gives the
claim with $C_{v'}=2\max(1/r_{v'},1)$. In~\textup{(v)}, the case $i=0$ is
\eqref{eq:flow-bounds}. For $i\ge1$, $y\in D_L$, and large $j$, we apply the
local derivative estimate \cite[Lemma~B.1, (B.1)]{MT} on $[0,1]$ with
curvature constant $A\ge1$ and radius $r_A=3C_1\sqrt A$ on the initial
ball $B_0(y,2r_A)\subset D_{L+2r_A}\Subset U_j$, where $|\Rm|_t\le A/t$
($0<t\le1$) by \eqref{eq:flow-bounds}. The time threshold
$\min\{A,r_A^2/(9C_1^2A)\}=1$ of its proof covers $0<t\le1$.

For~\textup{(i)}, at $t=1$ we have $|\Rm|_1\le A$ and
$|B_1(y,r_1)|_1\ge v_Lr_1^3$ ($r_1\le1$) for $y\in D_L$, so
item~\textup{(iv)} provides $r_L=r_L(\lambda,v,A)\in(0,1/4]$ such that
$B_1(y,4r_L)$ is normal for every $y\in D_L$. Pick a maximal $r_L$-separated net $\{y_a\}$ of $D_L$ for $d_1$. Relative
volume comparison and the lower volume bound on the disjoint balls
$B_1(y_a,r_L/2)$ bound its size independently of $j$. For each $a$, let
$\psi_a$ be a smooth cutoff function of $d_1(y_a,\cdot)$ on $B_1(y_a,4r_L)$,
equal to $1$ on $B_1(y_a,2r_L)$ and $0$ outside $B_1(y_a,3r_L)$. By the
estimate for $\nabla^2(d^2/2)$ in~\textup{(iv)}, each $\psi_a$ has uniformly
bounded $g_j(1)$-gradient and Hessian. By maximality of the net,
$D_L\subset\bigcup_a B_1(y_a,2r_L)$. Since $3r_L\le3/4$,
\cite[Corollary~3.3, (3.5)]{ST} with initial radius $1+C_1\sqrt A$ gives
$\bigcup_a\overline{B_1(y_a,3r_L)}\subset D_{L+2+C_1\sqrt A}$. Define the
time-independent function $\chi=1-\prod_a(1-\psi_a)$ on $U_j$. By the length
bounds in~\textup{(ii)}, $|d\chi|_t\le C_L$ for $0\le t\le1$. For vector
fields $X_1,X_2,X_3$ we have
$g\bigl((\partial_t\nabla)_{X_1}X_2,X_3\bigr)=-(\nabla_{X_1}\Ric)(X_2,X_3)-(\nabla_{X_2}\Ric)(X_1,X_3)+(\nabla_{X_3}\Ric)(X_1,X_2)$.
{Hence, by~\textup{(v)}, at time $u$ the time derivative of $\nabla^2\chi$ has
$g_j(u)$-norm at most $C|\nabla\Ric|_u\,|d\chi|_u\le C_Lu^{-3/2}$. Because $\Ric\ge-kg$ with $k\le1$,
the $g_j(t)$-norm of any covariant two-tensor at time $t\le u$ is at most
$\exp(2k(u-t))\le\exp(2)$ times its $g_j(u)$-norm. Integrating $C_Lu^{-3/2}$ from
$t$ to $1$ bounds $|\nabla^2\chi|_t$, and taking the trace gives
$|\Delta_t\chi|\le C_Lt^{-1/2}$, proving \eqref{eq:cutoff}.}
\end{proof}

{The next inequality bounds a nonnegative heat supersolution from below at one
point in terms of both an earlier spatial slice integral and an earlier
nonnegative heat source.}

\begin{lemma}\label{lem:forward}
In units of length $r>0$ and time $r^2$, consider a smooth three-dimensional
local Ricci flow $g(s)$ on a time slab $[t_1-\tau_1,t_1]$ of duration
$\tau_1>0$ about a point $x$. Given $K>0$, $0<\tau_0\le\tau_1$, and
$F<\infty$, there exists a radius $r_0=r_0(K,\tau_0,\tau_1,F)<\infty$
with the following property. Suppose that for every $s\in[t_1-\tau_1,t_1]$,
the ball $B_s(x,r_0)$ is compactly contained in the flow domain and
$|\Rm|_s\le K$ on this ball. Then there exist nonnegative
functions $\Psi(t_1-s,y)$ ($t_1-\tau_1\le s<t_1$), supported in $B_s(x,r_0)$,
with $\Psi(t_1-s,y)\ge C(K,\tau_0,\tau_1,F)^{-1}$ whenever $\tau_0\le
t_1-s\le\tau_1$ and $d_s(x,y)\le F$, such that the following holds. Let $u\ge0$ be a smooth function with $f=(\partial_s-\Delta_s)u\ge0$ on
$\bigcup_{s\in[t_1-\tau_1,t_1]}\{s\}\times B_s(x,r_0)$. Then for every
$s\in[t_1-\tau_1,t_1)$,
\begin{equation}\label{eq:forward}
 u(t_1,x)\ge\int\Psi(t_1-s,y)u(s,y)\,dV_s(y)
 +\int_s^{t_1}\!\int\Psi(t_1-s',y)f(s',y)\,dV_{s'}(y)\,ds'.
\end{equation}
Before rescaling, if $\tau_0r^2\le t_1-s\le\tau_1r^2$ and $d_s(x,y)\le Fr$,
then $\Psi(t_1-s,y)\ge C(K,\tau_0,\tau_1,F)^{-1}r^{-3}$ in the slice integral
of \eqref{eq:forward}. {Likewise, if $\tau_0r^2\le t_1-s'\le\tau_1r^2$ and
$d_{s'}(x,y)\le Fr$, then $\Psi(t_1-s',y)\ge C(K,\tau_0,\tau_1,F)^{-1}r^{-3}$
in the source integral.}
\end{lemma}

\begin{proof}
{We adapt the Cheeger--Yau heat-kernel comparison (cf.\ \cite[\S6]{Mao}) to the
time-dependent distance. We work in the scaled units ($r=1$) and set
$\tau=t_1-s\in(0,\tau_1]$ and $d=d_s(x,y)$. With $r_0$ chosen below,
$|\Rm|\le K$ gives $|\Ric|\le C_2K$ on the balls $B_s(x,r_0)$. Hence the proofs
of the Laplacian comparison and first-variation bounds in
Lemma~\ref{lem:cutoff}\textup{(iii)--(iv)}, with $\Ric_{g(s)}\ge-C_2K\,g(s)$ in
place of $\Ric_{g_j(t)}\ge-kg_j(t)$, give a constant $C_K\ge0$ depending only on
$K$ such that $\Delta_s d-\partial_\tau d\le2/d+C_K d$ distributionally on
$B_s(x,r_0)\setminus\{x\}$, with nonpositive singular part on the cut locus.}

{Set $\varrho(\tau)=\exp(C_K\tau)$, $\zeta(\tau)=\int_0^\tau\varrho^2$,
$r_1=1+\varrho(\tau_1)\max(F,0)$, and $r_0=r_1+1$. On $\R^3$ with radial
coordinate $a\ge0$, let $\phi(a)=(1-a^2/r_1^2)_+^2$. For $a<r_1$ we have
$\Delta_{\R^3}\phi=(-12+20a^2/r_1^2)/r_1^2$, which is negative only when
$a^2/r_1^2<3/5$ (where $\phi\ge4/25$); hence
$\Delta_{\R^3}\phi\ge-75\phi/r_1^2$ for $a<r_1$. Since
$\phi(r_1)=\phi_a(r_1)=0$, this inequality holds distributionally on $\R^3$.
Let $G_\zeta(a)=(4\pi\zeta)^{-3/2}\exp(-a^2/(4\zeta))$ be the Euclidean heat
kernel, and set $\mathcal G(\zeta,a)=\exp(-75\zeta/r_1^2)G_\zeta(a)\phi(a)$.
Since $G_\zeta$ and $\phi$ are nonincreasing in $a$, we have
$\mathcal G_a\le0$ and $\mathcal G_\zeta\le\mathcal G_{aa}+2\mathcal G_a/a$.
Substituting $a=\varrho d$ and using $\zeta'=\varrho^2$, we obtain}
\[
 (\partial_\tau-\Delta_s)\mathcal G(\zeta,\varrho d)
 \le\mathcal G_a\bigl[2\varrho/d+\varrho'd-\varrho(\Delta_s d-\partial_\tau d)\bigr]\le0.
\]
{Because $\mathcal G_a\le0$, this inequality persists distributionally across
the cut locus in $\{\varrho d<r_1\}$. Moreover, $\mathcal G(\zeta,\varrho d)$
is smooth at $x$ and vanishes to first order on $\{\varrho d=r_1\}$, so no
boundary measure arises on this set.}

{Since $|R|\le\sqrt3\,C_2K$ on $B_s(x,r_0)$, the function
$\Psi(\tau,y)=\exp(-\sqrt3\,C_2K\tau)\mathcal G(\zeta(\tau),\varrho(\tau)d)$
satisfies $(\partial_\tau-\Delta_s+R)\Psi\le0$ distributionally and is
compactly supported in $B_s(x,r_0)$ (as $\varrho\ge1$). Whenever
$\tau_0\le\tau\le\tau_1$ and $d\le F$, we have $\varrho d\le r_1-1$, so
$\Psi\ge C(K,\tau_0,\tau_1,F)^{-1}$. As $\tau\downarrow0$, we have
$\varrho(\tau)\to1$, $\zeta(\tau)/\tau\to1$, and $\phi(0)=1$, so passing to
$g(t_1)$-normal coordinates at $x$ shows that
$\Psi(\tau,\cdot)\,dV_{t_1-\tau}$ converges weakly to $\delta_x$.
For $0<\tau'<t_1-s$, we differentiate $\int\Psi(t_1-s',y)u(s',y)\,dV_{s'}(y)$
in $s'\in[s,t_1-\tau']$ using $\partial_{s'}dV_{s'}=-R\,dV_{s'}$,
$(\partial_{s'}-\Delta_{s'})u=f\ge0$, and the inequality for $\Psi$;
integrating and letting $\tau'\downarrow0$ yields \eqref{eq:forward}. Scaling
lengths back by $r$ and times by $r^2$ multiplies $\Psi$ by $r^{-3}$ and
leaves $f\,ds'$ unchanged.}
\end{proof}

\section{Evolution of Ricci eigenvalues and the large-curvature region}\label{sec:large}

\begin{definition}\label{def:eigen}
{Under Setting~\ref{set:flows}, let $S_0=R^p{}_q+k\,\delta^p{}_q$, let
$\lambda_1\le\lambda_2\le\lambda_3$ be its pointwise eigenvalues, and let
$e=\lambda_3-\lambda_2\ge0$. Then $\lambda_1\ge0$ by \eqref{eq:flow-bounds}, and
$m=\tr S_0=\lambda_1+\lambda_2+\lambda_3$. Let $D_t$ denote componentwise time
differentiation in local frames $E=\{E_i\}_{i=1}^3$ that are
$g_j(0)$-orthonormal at $t=0$ and satisfy $(\partial_t E_i)^p=R^p{}_qE_i^q$.
This ODE preserves $g_j(t)(E_i,E_{i'})$, so these frames stay
$g_j(t)$-orthonormal. Here $R^p{}_q$ is the Ricci endomorphism of $g_j(t)$ and $I=(\delta^p{}_q)$ the identity, as in Remark~\ref{rem:conjecture}. On scalar functions, $D_t=\partial_t$.
Set $\mathcal L=D_t-\Delta_t$ and $Q=\mathcal L-R$, where on tensors $\Delta_t$
is the $g_j(t)$-connection Laplacian and only $D_t$ is componentwise.}
\end{definition}

{Under Setting~\ref{set:flows} and Definition~\ref{def:eigen}, for any smooth,
time-independent, compactly supported scalar function $\phi$ on $U_j$ and
smooth scalar function $f$, integrating by parts in space and using
$\partial_t dV_t=-R\,dV_t$ gives}
\begin{equation}\label{eq:ibp-time}
 \frac d{dt}\int\phi f\,dV_t=\int(\phi Qf+f\Delta_t\phi)\,dV_t.
\end{equation}

{Smooth approximations of the least and largest eigenvalues of $S_0$ give the
slice bound $\sup_{0\le t\le1}\int_{D_L}m\,dV_t\le C_LP_j$, a spacetime bound
on $m(\lambda_1+e)$, and an $L^1$ bound on the heat source of a smooth upper
approximation of $\lambda_1$.}

\begin{lemma}\label{lem:mass}
Assume Setting~\ref{set:flows} and Definition~\ref{def:eigen}, and fix
$L'<\infty$. There exist
smooth functions $z$ (defined for all sufficiently
large $j$) with $\lambda_1\le z\le\lambda_1+1/j$ such that, for every fixed
$D_L\subset D_{L'}$,
\begin{equation}\label{eq:mass}
 \sup_{0\le t\le1}\int_{D_L}(m+z)\,dV_t
 +\int_0^1\!\int_{D_L}\bigl(m(\lambda_1+e)+z^2+|Qz|\bigr)\,dV_t\,dt
 \le C_LP.
\end{equation}
Moreover, for any cutoff $\chi$ from Lemma~\ref{lem:cutoff} supported in
$D_{L'}$,
\begin{equation}\label{eq:z-cutoff-o}
 \int_0^1\!\int|\Delta_t\chi|z\,dV_t\,dt+\int\chi z(1)\,dV_1=o(P)
 \qquad(j\to\infty).
\end{equation}
\end{lemma}

\begin{proof}
In dimension three the Weyl tensor vanishes, so in a Ricci eigenframe with
unshifted eigenvalues $\mu_1,\mu_2,\mu_3$ the curvature operator is diagonal with
sectional curvatures $(\mu_1+\mu_2-\mu_3)/2$ and its cyclic permutations \cite[Theorem~8.1]{Ham82}. Hence
$|\Rm|\le C(m+k)$ and $m\le C_A/t$, where $C_A>0$ depends only on $A$ and may
change from line to line. Hamilton's mixed Ricci equation \cite[\S9, (9.9)]{ST} (see \cite[\S7]{Ham82}) reads
$\partial_t R^p{}_q=\Delta R^p{}_q+\mathcal P^p{}_q$ with
$\mathcal P^p{}_q=2R^p{}_{iqr}R^{ir}$. Differentiating the matrix of any mixed
tensor $G^p{}_q$ in the moving frame of Definition~\ref{def:eigen} adds the
commutator $G^p{}_r R^r{}_q-R^p{}_r G^r{}_q$ to its fixed-frame time
derivative, and this commutator vanishes when $G^p{}_q=R^p{}_q$. The reaction of $\mathcal L(R^p{}_q)$ in the $\mu_1$-direction is therefore
\begin{equation}\label{eq:frame-reaction}
 (\mu_1+\mu_2-\mu_3)\mu_2+(\mu_1+\mu_3-\mu_2)\mu_3=\mu_1(\mu_2+\mu_3)+(\mu_2-\mu_3)^2;
\end{equation}
taking the trace yields $\mathcal Lm=2|\Ric|^2$, while subtracting
$R\mu_1=\mu_1(\mu_1+\mu_2+\mu_3)$ leaves $(\mu_2-\mu_3)^2-\mu_1^2$ for the reaction of $Q(R^p{}_q)$ in the
$\mu_1$-direction.
Since $QI=-RI$ and $R=m-3k$, substituting $\mu_1=\lambda_1-k$, $\mu_2=\lambda_2-k$, $\mu_3=\lambda_3-k$ for
$S_0=R^p{}_q+k\,\delta^p{}_q$ in the least eigendirection and for $S_0+kI$ in
the largest eigendirection gives the reaction terms
\begin{equation}\label{eq:rayleigh}
 q_1=e^2-\lambda_1^2-km+2k\lambda_1+2k^2,\qquad
 q_3=-(m-2\lambda_1)(\lambda_1+e)-2k(m-\lambda_3)+5k^2.
\end{equation}
For $q_3$ we used $\lambda_3^2-(\lambda_2-\lambda_1)^2=(m-2\lambda_1)(\lambda_1+e)$.

For $a>0$ and symmetric $3\times3$ matrices $X$, define smooth approximations
\cite[\S3.1]{DA} of the extreme eigenvalues by
\begin{equation}\label{eq:spherical-extrema}
 F^+_a(X)=a\log\bigl(\tr\exp(X/a)/3\bigr),\qquad F^-_a(X)=-F^+_a(-X).
\end{equation}
Both functions are smooth and $O(3)$-invariant, and
$F^\pm_a(X+\nu I)=F^\pm_a(X)+\nu$ for every $\nu\in\R$. Moreover,
$\lambda_{\max}(X)-a\log3\le F^+_a(X)\le\lambda_{\max}(X)$ and
$\lambda_{\min}(X)\le F^-_a(X)\le\lambda_{\min}(X)+a\log3$. Jensen's
inequality gives $3F^+_a(X)\ge\tr X$. Since
$\log\tr\exp(X)=\sup\{\tr(X'X)-\tr(X'\log X')\}$ over positive definite symmetric
matrices $X'$ of trace $1$, $F^+_a$ is convex and $F^-_a$ is concave. 

{In an
orthonormal eigenbasis $\{n_i\}$ of $X$ with eigenvalues $\lambda_i(X)$,
$(F^\pm_a)'(X)[V]=\sum_{i=1}^3 \pi_i^\pm V(n_i,n_i)$, where
$\pi_i^\pm=\exp(\pm\lambda_i(X)/a)/\sum_{i'=1}^3\exp(\pm\lambda_{i'}(X)/a)$. With $\lambda_+=\lambda_{\max}(X)$ and $\lambda_-=\lambda_{\min}(X)$, the
entropy bound $-\sum_{i=1}^3 \pi_i^\pm\log \pi_i^\pm\le\log3$ implies $\sum_{i=1}^3
\pi_i^\pm|\lambda_i(X)-\lambda_\pm|\le a\log3$ as well as
$|(F^\pm_a)'(X)[X]-F^\pm_a(X)|\le a\log3$.
Set $\widehat L=L'+4+2C_1\sqrt A$, the radius reached from $D_{L'}$ by two
applications of Lemma~\ref{lem:cutoff}\textup{(i)}, each adding $2+C_1\sqrt A$.
For large $j$, $\overline D_{\widehat L}\subset U_j$ and $g_j$ is smooth on
$[0,1]\times\overline D_{\widehat L}$, including at $t=0$. On this region,
$QS_0$ and $Q(S_0+kI)$ are diagonal in an eigenbasis of $S_0$ by
\eqref{eq:frame-reaction}, with entries $2|\Ric|^2-4\mu_i^2+2R\mu_i-R^2-\tilde kR$,
where $\mu_i=\lambda_i-k$, and $\tilde k=k$ for $QS_0$ and $\tilde k=2k$ for
$Q(S_0+kI)$. Pick $C_{j,L'}>0$ so that $|R|\le C_{j,L'}$ and each entry is
$C_{j,L'}$-Lipschitz in $\lambda_i$ on $[0,1]\times\overline D_{\widehat L}$.
By \eqref{eq:rayleigh}, the entry equals $q_1$ when $i=1$ and $\tilde k=k$,
and $q_3$ when $i=3$ and $\tilde k=2k$.} Since also $(F^+_a)'(S_0+kI)=(F^+_a)'(S_0)$,
both $|(F^-_a)'(S_0)[QS_0]-q_1|$ and $|(F^+_a)'(S_0+kI)[Q(S_0+kI)]-q_3|$
are at most $C_{j,L'}a\log3$. In the chain rule for $\mathcal L$ in moving
frames, the Hessian terms have the required signs because $F^-_a$ is concave
and $F^+_a$ is convex. For $F^-_a(S_0)$ and $F^+_a(S_0+kI)$, the zeroth-order
term of $Q$ adds an error of at most $|R|a\log3\le C_{j,L'}a\log3$ on
$[0,1]\times\overline D_{\widehat L}$. Choose $a=a_j>0$, depending on $j$ and
$L'$, with $(6C_{j,L'}+3)a_j\log3\le1/j$. Set $z=F^-_{a_j}(S_0)$ and
$u=3(F^+_{a_j}(S_0)+k)$; then $u\ge m+3k\ge3k>0$ by
\eqref{eq:spherical-extrema} and Jensen's inequality. These bounds give, on
$[0,1]\times D_{\widehat L}$ and hence on $[0,1]\times D_{L'}$,
\begin{equation}\label{eq:z-Z}
 \begin{gathered}
 \lambda_1\le z\le\lambda_1+1/j,\qquad Qz\ge q_1-1/j,\qquad
 0\le3(\lambda_3+k)-u\le1/j,\\
 Qu\le-m(\lambda_1+e)+15k^2+1/j.
 \end{gathered}
\end{equation}
The last bound uses $3(m-2\lambda_1)=m+2(m-3\lambda_1)\ge m$ and $m-\lambda_3\ge0$.

Now fix $D_L\subset D_{L'}$ ($L\le L'$) and take cutoffs $\chi_1,\chi_2$ from
Lemma~\ref{lem:cutoff}\textup{(i)} depending only on $L$ (not on $L'$ or
$\widehat L$). Here $\chi_1=1$ on $D_L$ with $\supp\chi_1\subset D_{L_1}$
($L_1=L+2+C_1\sqrt A$), while $\chi_2=1$ on $D_{L_1}$ with
$\supp\chi_2\subset D_{L_2}$ ($L_2=L+4+2C_1\sqrt A\le\widehat L$). Let $f(t)=\int\chi_2^8u\,dV_t$. By \eqref{eq:cutoff},
$|\Delta_t\chi_2^8|\le C_Lt^{-1/2}\chi_2^6$. Since $u\le C_A/t$ and
$|\supp\chi_2|_t\le|D_{L_2}|_t\le C_L$ by Lemma~\ref{lem:cutoff}\textup{(ii)},
H\"older's inequality gives $\int\chi_2^6u\,dV_t\le C_Lt^{-1/4}f(t)^{3/4}$.
{Combining these bounds with \eqref{eq:ibp-time} and \eqref{eq:z-Z}, we obtain}
\[
 f'(t)+\int\chi_2^8m(\lambda_1+e)\,dV_t
 \le C_L(k^2+1/j)+C_Lt^{-3/4}f(t)^{3/4}.
\]
{Since $f(0)\le C_LP$ by \eqref{eq:init-mass} on $D_{L_2}$ and
$|D_{L_2}|_0\le C_L$, integrating this inequality over $t\in[0,1]$ and using
$f^{3/4}\le1+f$
bounds $\sup_{0\le t\le1}f(t)$ and
$\int_0^1\int_{D_{L_1}}m(\lambda_1+e)\,dV_t\,dt$ by $C_LP$.} Because
$m\le3\lambda_3\le u+1/j$, $z\le\lambda_1+1/j\le m+1/j$, and
$z^2\le2\lambda_1^2+2/j^2\le2m\lambda_1+2/j^2$, the same bound holds for
$\sup_{0\le t\le1}\int_{D_{L_1}}(m+z)\,dV_t$ and
$\int_0^1\int_{D_{L_1}}z^2\,dV_t\,dt$.

It remains to bound $|Qz|=(Qz)_++(Qz)_-$. By \eqref{eq:rayleigh} and
\eqref{eq:z-Z}, $(Qz)_-\le\lambda_1^2+km+1/j$, and the spacetime integral of
the right-hand side on $D_{L_1}$ is at most $C_LP$. Also, \eqref{eq:ibp-time}
applied to $z$ and $\chi_1$ gives
$\int_0^1\int\chi_1Qz\,dV_t\,dt\le\int\chi_1z(1)\,dV_1+\int_0^1\int|\Delta_t\chi_1|z\,dV_t\,dt$.
{By the slice bound on $D_{L_1}\supset\supp\chi_1$ and \eqref{eq:cutoff} on
$(0,1]$, both terms on the right are at most $C_LP$. Writing
$(Qz)_+=Qz+(Qz)_-$ and using the bound on $(Qz)_-$ once more, we obtain
\eqref{eq:mass} on $D_L$, also for $L=L'$.}

{To prove \eqref{eq:z-cutoff-o}, let $\chi$ be a cutoff from
Lemma~\ref{lem:cutoff}\textup{(i)} for a fixed $L$, supported in $D_{L'}$. By
\eqref{eq:cutoff}, $|\Delta_t\chi|\le C_\chi t^{-1/2}$ where $C_\chi=C_L>0$ is
the constant of Lemma~\ref{lem:cutoff}\textup{(i)} depending only on
$L,\lambda,v,A$, independent of $j$.} At $t=1$, one has $z(1)\le C_A$ and
$|\supp\chi|_1\le|D_{L'}|_1\le C_{L'}$. Hence $\int\chi z(1)\,dV_1$ is
bounded independently of $j$ and is $o(P)$. For fixed $h\in(0,1]$, split
$\int_0^1\int|\Delta_t\chi|z\,dV_t\,dt$ at $h$. By the slice bound
\eqref{eq:mass} on $D_{L'}\supset\supp\chi$, the integral over $(0,h]$ is at
most $C_\chi C_{L'}P\int_0^h t^{-1/2}\,dt=2C_\chi C_{L'}P\sqrt h$. On
$[h,1]$, $z\le C_A/t$ bounds the integral independently of $j$ at fixed $h$.
We divide by $P$ and send $j\to\infty$ before $h\downarrow0$ to obtain
\eqref{eq:z-cutoff-o}.
\end{proof}

Using the codimension-two neck decomposition of $(M_j,g_j(0))$, we bound the
unnormalized integral of $\lambda_1/t$ where $tm\ge\gamma$.

\begin{proposition}\label{prop:large-curv}
Under Setting~\ref{set:flows} and Definition~\ref{def:eigen}, for every fixed
$L<\infty$ and $\gamma>0$,
\begin{equation}\label{eq:large-curv}
 \int_0^1\!\int_{D_L\cap\{tm\ge\gamma\}}\frac{\lambda_1}t\,dV_t\,dt\le C_{L,\gamma},
\end{equation}
where $C_{L,\gamma}>0$ depends only on $L,\gamma,\lambda,v,A$.
\end{proposition}

\begin{proof}
Since $k\le1$, write $\hat\lambda_1=\lambda_{\min}(R^p{}_q)+1\ge\lambda_1$ and $\hat m=R+3\ge m$,
where $\lambda_{\min}(R^p{}_q)$ denotes the least eigenvalue of $R^p{}_q$. It
suffices to bound the integral of $\hat\lambda_1/t$ over $D_L\cap\{t\hat m\ge\gamma\}$.

Given $A,v',\gamma>0$, we claim that there exist
$\epsilon=\epsilon(A,v',\gamma)>0$ and $C_3=C_3(A,v',\gamma)>1$ with the
following property. Let $(M,g(0),o)$ be a smooth complete pointed
three-manifold with $\Ric_{g(0)}\ge-k'g(0)$, $0\le k'\le\epsilon$, and
$|B_0(o,1)|_0\ge v'$. Suppose $B_0(o,1)$ is $(2,\epsilon)$-symmetric in the
sense of Cheeger, Jiang and Naber \cite[Definition~1.3 and Remark~1.4]{CJN}.
That is, for some metric space $\Sigma_0$, the Gromov--Hausdorff distance from
$B_0(o,1)$ to the unit ball about a vertex of $\R^2\times C(\Sigma_0)$ is less
than $\epsilon$. Let $0<t_0\le C_3^{-2}$, and let $g(u)$, $0\le u\le t_0$, be a
smooth Ricci flow on a neighborhood of $\overline{B_0(o,4)}$ starting from
$g(0)$, with
$\Ric_{g(u)}\ge-k'g(u)$ for $0\le u\le t_0$ and $|\Rm|_u\le A/u$ for
$0<u\le t_0$. Then
\begin{equation}\label{eq:sym-small}
 t_0\bigl(R(t_0,o)+3k'\bigr)<\gamma
 \qquad(0<t_0\le C_3^{-2}).
\end{equation}

If the claim fails, there are counterexamples $(M_i,g_i(u),o_i)$, unrelated
to the flows of Setting~\ref{set:flows}, with $\epsilon_i,k_i'\to0$,
$0<t_i\to0$, and $t_i(R(t_i,o_i)+3k_i')\ge\gamma$. View each
complete $(M_i,g_i(0))$ as a constant pointed limit and halve initial lengths,
so the tested radius is $1/2<1$ and unit volume is $\ge v'/8$. From
$(2,\epsilon_i)$-symmetry of $B_0(o_i,1)$, the half-radius step in the proof
of \cite[Theorem~1.14]{CJN} makes $B_0(o_i,1/2)$
$(3,\tilde\epsilon_i)$-symmetric for some $\tilde\epsilon_i>0$ with
$\tilde\epsilon_i\to0$. Scaling original initial lengths by $8$ turns
$B_0(o_i,1/2)$ into the $4$-ball, with $\Ric\ge-(k_i'/64)g$ and unit volume
bounded below by relative comparison. By \cite[Theorem~4.3]{CJN}, every ball
in $B_0(o_i,3/8)$ is $(3,\hat\epsilon_i)$-symmetric in original units for some
$\hat\epsilon_i>0$ with $\hat\epsilon_i\to0$. Relative volume comparison bounds by $Cr_1^{-3}$ the number of points at
relative separation $r_1$ in each such ball. Hence, for fixed small $r_1>0$
and small $\hat\epsilon_i$, the cone factor $C(\Sigma)$ of the model
$\R^3\times C(\Sigma)$ of each such ball is a point, since otherwise $\R^3$
times a ray of $C(\Sigma)$ would contain a four-dimensional half-ball with at
least $C^{-1}r_1^{-4}$ such points.
Because eccentricity in a closed Euclidean ball identifies the center up to
Gromov--Hausdorff error, after scaling lengths by $t_i^{-1/2}$, each
$(\overline{B_0(o_i,r_2\sqrt{t_i})},o_i)$ ($r_2>0$) converges in pointed
Gromov--Hausdorff distance to $(\overline{B_{\R^3}(0,r_2)},0)$.

Now write $\widehat g_i=t_i^{-1}g_i(t_i)$; on the compactly contained
ball $B_0(o_i,3)$, \cite[Lemma~A.4]{MT} uniformly bounds $|B_u(o_i,1)|_u$ from
below for $0<u<t_i$ and large $i$. For such $u$ and $i$, relative comparison gives
$|B_u(o_i,\sqrt{t_i})|_u\ge C_{A,v'}^{-1}t_i^{3/2}$ with $C_{A,v'}>0$
depending only on $A$ and $v'$. Continuity as $u\uparrow t_i$ then gives
$|B_{\widehat g_i}(o_i,1)|_{\widehat g_i}\ge C_{A,v'}^{-1}>0$ for large $i$. Applied on
$B_0(o_i,3)$ at time $t_i$, \cite[Lemma~B.1]{MT} bounds all
$\widehat g_i$-covariant curvature derivatives on $B_{t_i}(o_i,2)$. Also,
\cite[Corollary~3.3, (3.5)]{ST} keeps each fixed
$B_{\widehat g_i}(o_i,r_2)$ compactly contained in $B_{t_i}(o_i,2)\subset B_0(o_i,3)$ for
large $i$. Sending $r_2\to\infty$ in \cite[Lemma~B.2]{MT} and diagonalizing yields a
smooth complete pointed limit $(M_\infty,g_\infty,o)$ with $\Ric_{g_\infty}\ge0$.

As in \cite[proof of Lemma~A.2, Case~1]{DSS}, we show that $g_\infty$ is flat.
Fix $r_2>0$ and let $d_{t_i^{-1}g_i(0)}$ and $d_{\widehat g_i}$ be the
distances of $t_i^{-1}g_i(0)$ and $\widehat g_i$. For large $i$, initial
minimizing segments joining points of $B_0(o_i,(r_2+C_1\sqrt A+2)\sqrt{t_i})$
stay in $B_0(o_i,3)$, so for such points length growth and
\cite[Corollary~3.3, (3.5)]{ST} at either endpoint give
$d_{t_i^{-1}g_i(0)}-C_1\sqrt A\le d_{\widehat g_i}\le
\exp(k_i't_i)d_{t_i^{-1}g_i(0)}$. Hence
$\overline{B_{\widehat g_i}(o_i,r_2)}$ lies in that initial ball, and
truncating at scaled radius $r_2$ along minimizing segments from $o_i$ shows
in the limit $i\to\infty$ that
$d_{\mathrm{GH}}(\overline{B_{g_\infty}(o,r_2)},\overline{B_{\R^3}(0,r_2)})\le C\sqrt A$,
with $C$ independent of $r_2$. Thus $(M_\infty,r_2^{-2}g_\infty,o)$ converges to $(\R^3,0)$ in the pointed
Gromov--Hausdorff sense as $r_2\to\infty$, so $\R^3$ is a tangent cone at
infinity of the complete manifold $(M_\infty,g_\infty)$, which has
$\Ric_{g_\infty}\ge0$. By Colding's theorem \cite[Theorem~0.3]{Col},
$(M_\infty,g_\infty)$ is isometric to $\R^3$. This contradicts
$R_{g_\infty}(o)=\lim_{i\to\infty}t_iR(t_i,o_i)\ge\gamma$ and proves
\eqref{eq:sym-small}.

For $\eta>0$ and $0<\delta<1$ on $(M_j,g_j(0))$, let $\mathcal
N=B_0(p,2r)\setminus\overline B_{r_x}(\mathcal C)$ be a smooth
$(1,\delta,\eta)$-neck in $B_0(p,2r)$ \cite[Definitions~2.3--2.4 and
Remark~2.6]{CJN}. Here $\mathcal C\subset B_0(p,2r)$ is relatively closed, and
$r_x>0$ is $\delta$-Lipschitz with disjoint balls $B_0(x,\tau^2r_x)$
($\tau=10^{-30}\omega_3$, where $\omega_3=4\pi/3$ is the volume of the Euclidean unit ball). The model volume-ratio change between
radii $\delta r_x$ and $r/\delta$ is $<\delta^2$~(n2). For $r_x\le r_0\le
r/\delta$, each $B_0(x,r_0)$ is not $(2,\eta)$-symmetric and is
$(1,\delta^2)$-symmetric with axis $L_{x,r_0}$ \cite[Remark~1.4]{CJN}.
Whenever $B_0(x,2r_0)\subset B_0(p,2r)$, this axis satisfies $L_{x,r_0}\subset
B_{\tau r_0}(\mathcal C)$ and $\mathcal C\cap B_0(x,r_0)\subset B_{\tau
r_0}(L_{x,r_0})$. Fix $v'>0$ and take $\delta$ sufficiently small depending on
$v',\eta$. Suppose $r^2\le2\delta^2$ and $r^{-3}|B_0(p,r)|_0>v'$. Then
$\Ric_{r^{-2}g_j(0)}\ge-2\delta^2(r^{-2}g_j(0))$ on $M_j$. Under these
conditions, the packing measure $\mu=\sum_{x\in\mathcal C}r_x\delta_x$
satisfies \cite[Definition~2.8 and Lemma~9.11, (9.27)]{CJN}
\begin{equation}\label{eq:packing}
 \mu\bigl(B_0(x,r_0)\bigr)\le Cr_0
 \qquad\bigl(x\in\mathcal C,\ r_x\le r_0,\ B_0(x,2r_0)\subset B_0(p,2r)\bigr).
\end{equation}

We claim that for any such neck there is a single initial Lipschitz curve
$\Gamma\subset B_0(p,3r/2)$ of initial length at most $Cr$ containing
$\mathcal C\cap B_0(p,5r/4)$. Put $\tilde r=r/64$ and choose a maximal
$\tilde r$-separated subset of $\mathcal C\cap B_0(p,5r/4)$. Relative volume comparison bounds its size by $C$. Fix a point $x_0$ of this subset. Since
$\mathcal C\cap\overline{B_0(x_0,16\tilde r)}$ is compact, $\min r_x>0$ there,
so this set is finite by disjointness of the balls $B_0(x,\tau^2r_x)$. {If
$r_{x_0}>8\tilde r$, the Lipschitz bound on $r_x$ gives $r_x>\tilde r$ on
$\mathcal C\cap\overline{B_0(x_0,\tilde r)}$. Disjointness of the balls
$B_0(x,\tau^2\tilde r)$ and volume comparison then leave at most $C$ centers in
$\overline{B_0(x_0,\tilde r)}$. Joining them to $x_0$ and back by minimizing
segments in $B_0(x_0,5\tilde r)$ gives a curve of length at most $C\tilde r$.}

{If $r_{x_0}\le8\tilde r$, start with the star graph joining $x_0$ to all
other points of $\mathcal C\cap\overline{B_0(x_0,\tilde r)}$, and subdivide
edges as follows. Let $(x,x')$ be an edge of length
$d=d_0(x,x')>\max(r_x,r_{x'})$, and put $r_0=2d$. Then $B_0(x,r_0)$ is
$(1,\delta^2)$-symmetric with axis $L_{x,r_0}$, and its Gromov--Hausdorff
approximation has distortion at most $\nu_0r_0$, where $\nu_0=C\delta^2$.
Hence $x$ and $x'$ lie within $\tau r_0$ of two points of $L_{x,r_0}$ whose
coordinates along the $\R$-factor differ by at most $d+(2\tau+\nu_0)r_0$. The
midpoint of these two points on $L_{x,r_0}$ lies within $\tau r_0$ of some center
$x''\in\mathcal C$. We replace $(x,x')$ by the edges $(x,x'')$ and $(x'',x')$;
for small $\delta$, each has length at most
$d/2+(3\tau+3\nu_0/2)r_0\le3d/4$. Therefore every vertex produced in this way
lies within $\tilde r+\sum_{i\ge1}(3/4)^i\tilde r=4\tilde r$ of $x_0$, so
$B_0(x,2r_0)\subset B_0(x_0,8\tilde r)\subset B_0(p,2r)$ and
$r_x<r_0\le2\tilde r\le r/\delta$ at every step. Since $\min r_x>0$ on
$\mathcal C\cap\overline{B_0(x_0,4\tilde r)}$, the subdivision stops after
finitely many steps. Identifying repeated vertices gives a finite connected
graph; choose a spanning tree of it rooted at $x_0$. A tree edge $(x,x')$ with
child $x'$ cannot be subdivided, so $d\le\max(r_x,r_{x'})\le r_{x'}+\delta d$,
and hence $d\le r_{x'}/(1-\delta)$. Each vertex other than $x_0$ is the child
of exactly one tree edge, so \eqref{eq:packing} at $(x_0,8\tilde r)$ bounds the
total length of the tree by $\mu(B_0(x_0,8\tilde r))/(1-\delta)\le C\tilde r$.
Traversing each tree edge twice along minimizing segments, which stay in
$B_0(x_0,5\tilde r)$, and joining each root $x_0$ to $p$ and back, we obtain
the desired curve $\Gamma\subset B_0(p,3r/2)$ of initial length at most $Cr$.}

{Next, let $\Gamma$ be a parametrized Lipschitz curve in $D_{L+2}$, let
$\ell(u)$ be its $g_j(u)$-length, and let $d\ell_u$ be its arclength element,
counted with multiplicity. Given $F_0<\infty$, choose
$h_1=h_1(L,A,F_0)\in(0,1]$ such that, for $0<s\le h_1/2$, every ball used in
Lemma~\ref{lem:forward} below has radius at most $1$ before rescaling.} We claim
that there is a constant $C_{A,F_0}>0$, depending only on $A$ and $F_0$, such
that for every $0<h_2\le h_1$,
\begin{equation}\label{eq:curve-tube}
 \int_0^{h_2/2}\frac1s\int_{d_s(y,\Gamma)<F_0\sqrt s}\hat\lambda_1(s,y)\,dV_s(y)\,ds
 \le C_{A,F_0}\bigl(\ell(0)+\sqrt{h_2}\bigr).
\end{equation}
To prove this, let $z$ be as in \eqref{eq:z-Z} on a fixed initial ball
containing all balls used below. On $[s,2s]$, \eqref{eq:rayleigh} and
\eqref{eq:z-Z} give $\mathcal Lz\ge
e^2+\lambda_1(m-\lambda_1)-k(m+\lambda_1)+2k^2+R(z-\lambda_1)-1/j$. Since
$R\ge-3k$, $0\le z-\lambda_1\le1/j\le1$, $s\le1/2$, and $m\le C_A/s$, the
right-hand side is at least $-C_A/s$, with $1/j$ absorbed into $C_A$. {Hence
$z+1-k+C_A(u-s)/s$ is a smooth nonnegative heat supersolution for
$u\in[s,2s]$, and at $u=s$ it is at least $\lambda_1+1-k=\hat\lambda_1$.
Applying \eqref{eq:forward} of Lemma~\ref{lem:forward} from $s$ to $2s$, after
scaling lengths by $s^{-1/2}$, we obtain at every $y'\in\Gamma$}
\begin{equation}\label{eq:point-tube}
 (z+1-k+C_A)(2s,y')
 \ge C(A,1,1,F_0+2^{C_2A}+1)^{-1}s^{-3/2}\int_{B_s(y',(F_0+2^{C_2A}+1)\sqrt s)}\hat\lambda_1(s,y)\,dV_s(y),
\end{equation}
{where $C(A,1,1,F_0+2^{C_2A}+1)$ is the constant of Lemma~\ref{lem:forward}
and $2^{C_2A}$ is the length-comparison factor of
Lemma~\ref{lem:cutoff}\textup{(ii)} on $[s,2s]$.} We integrate
\eqref{eq:point-tube} in the time-$2s$ arclength parameter $a_0\in[0,\ell(2s)]$
of $y'$ against $d\ell_{2s}+\sqrt s\,\delta_0$, where $\delta_0$ is the Dirac
mass at $a_0=0$. For the right-hand side, given $y$ with $d_s(y,\Gamma)<F_0\sqrt s$,
pick $a_0$ at time-$s$ distance $<F_0\sqrt s$ from $y$. Then
$[\max(0,a_0-\sqrt s),a_0]$ has $(d\ell_{2s}+\sqrt s\,\delta_0)$-measure at
least $\sqrt s$. For each $y'$ with parameter in this interval, the arc from
$y'$ to $a_0$ has time-$2s$ length at most $\sqrt s$, hence time-$s$ length at
most $2^{C_2A}\sqrt s$, so $y\in B_s(y',(F_0+2^{C_2A}+1)\sqrt s)$. For the
left-hand side, differentiating the speed of $\Gamma$ gives
$-\ell'(u)=\int_\Gamma\Ric(\xi,\xi)\,d\ell_u$ for the unit tangent $\xi$, and
zero speed stays zero. Since $z\le\lambda_1+1/j=\lambda_{\min}(R^p{}_q)+k+1/j$,
we get $\int_\Gamma z\,d\ell_{2s}\le-\ell'(2s)+(k+1/j)\ell(2s)$, and the atom
at $a_0=0$ contributes at most $C_A\sqrt s/s$ by \eqref{eq:flow-bounds}. By
Fubini's theorem and $1/j\le1$, the integrand of \eqref{eq:curve-tube} at time
$s$ is at most $C_{A,F_0}\bigl(-\ell'(2s)+(2+C_A)\ell(2s)+s^{-1/2}\bigr)$,
where $-\ell'(2s)+(2+C_A)\ell(2s)\ge0$ because $\Ric\ge-g$. {We establish \eqref{eq:curve-tube} by integrating over $s\in(0,h_2/2)$ and
using $\ell(u)\le\exp(u)\ell(0)$, with the atom at $a_0=0$ also covering a
constant curve.}

{To cover $D_L$, put $v'=\tfrac12v_{L+4}(\lambda,v)>0$. For large $j$ and every
$0<r\le1$, Lemma~\ref{lem:flows}\textup{(iv)} and \eqref{eq:flow-bounds}
($k\le1$) yield $\Ric_{r^{-2}g_j(0)}\ge-r^2(r^{-2}g_j(0))$ globally on $M_j$
and $r^{-3}|B_0(y,r)|_0>v'$ for every initial ball $B_0(y,r)$ with
$y\in D_{L+4}$.} Fix
$\epsilon,C_3$ from \eqref{eq:sym-small}, then choose $\eta=\eta(v',\epsilon)>0$
and small $\delta=\delta(v',\epsilon,\eta)\in(0,1)$ so that the smooth neck
decomposition \cite[Theorem~2.12 and Remark~2.13, (2.18)--(2.19)]{CJN} (see
also \cite[Theorems~2.4 and~2.5]{JL}), \eqref{eq:packing}, and the midpoint
contraction apply. On any ball $B_0(\hat p,\hat r)$ ($\hat p\in D_L$,
$0<\hat r\le1$), this decomposition covers $B_0(\hat p,\hat r)$ with empty
singular remainder by smooth $(1,\delta,\eta)$-neck regions $\mathcal N_i\cap B_0(p_i,r_i)$ ($i\in I_1$), where $\mathcal N_i$ has centre set $\mathcal C_i$, and balls
$B_0(p_i,r_i)$ ($i\in I_2$) with $(2,2\eta)$-symmetric doubles. Moreover,
$\sum_{i\in I_1\cup I_2}r_i\le C_4\hat r$
with $C_4=C_4(v',\eta,\delta)\ge1$. For $0<r'<\hat r$,
write $S^1_{\epsilon,r'/\hat r}$ for the set of $x\in B_0(\hat p,\hat r)$ such that
no ball $B_0(x,s)$ with $r'\le s<\hat r$ is $(2,\epsilon)$-symmetric; this is the
quantitative stratum of \cite[Definition~1.5]{CJN} for $(M_j,\hat r^{-2}g_j(0),\hat p)$. Choose large $C_5,C_6\ge1$ depending on
$(v',\epsilon)$. Since the necks satisfy~(n2), \cite[proof of Lemma~2.17,
pp.~16--17]{CJN} gives $d_0(y,\mathcal C_i)\le C_5r'$ whenever
$y\in\mathcal N_i\cap S^1_{\epsilon,r'/\hat r}$ and
$C_5r'\le r_i$. Also, \cite[Lemma~2.18, (2.24)]{CJN} gives
$S^1_{\epsilon,r'/\hat r}\cap B_0(p_i,3r_i/2)=\emptyset$ for $i\in I_2$ whenever
$C_6r'\le r_i$.

Fix $\hat r=\hat r(A,v',\gamma,\eta,\delta)>0$ with
$C_4\hat r<\min(1/16,\delta/2,\sqrt\epsilon)$, cover $D_L$ by
boundedly many balls $B_0(\hat p,\hat r)$ ($\hat p\in D_L$), and retain
the pieces of their decompositions meeting $B_0(\hat p,\hat r)\cap D_L$. Every retained piece has
$p_i\in D_{L+1}$ and $r_i\le C_4\hat r<\delta/2$, so its scale-$r_i$ Ricci
lower bound is $-r_i^2\ge-2\delta^2$ with unit volume $>v'$. Whenever $C_3\sqrt
t<\hat r$, each $y\in B_0(\hat p,\hat r)\cap D_L$ with $t\hat m(t,y)\ge\gamma$ lies
in $S^1_{\epsilon,C_3\sqrt t/\hat r}$. Otherwise $B_0(y,r_0)$ is
$(2,\epsilon)$-symmetric for some $r_0\in[C_3\sqrt t,\hat r)$, contradicting
\eqref{eq:sym-small} at scale $r_0$ ($k'=r_0^2<\epsilon$, $t_0=t/r_0^2\le
C_3^{-2}$).

Choose $C_7=C_7(A,v',\gamma,\eta,\delta)\ge1$ with
$16C_3C_5\le\sqrt{C_7}$, $2C_3C_6\le\sqrt{C_7}$, and
$C_3C_4<\sqrt{C_7}$. For $0<t\le r_i^2/C_7$ (so $C_3\sqrt t<\hat r$),
$\{t\hat m\ge\gamma\}$ is disjoint from $B_0(p_i,r_i)\cap B_0(\hat
p,\hat r)\cap D_L$ for $i\in I_2$. For the same range of $t$, on $\mathcal N_i\cap
B_0(p_i,r_i)\cap B_0(\hat p,\hat r)\cap D_L$ it lies within
$d_0$-distance $2C_3C_5\sqrt t\le r_i/8$ of $\mathcal
C_i\cap B_0(p_i,5r_i/4)$. On this same intersected
neck region, length growth $\exp(t)\le\exp(1)$ for $0<t\le r_i^2/C_7$ therefore
places $\{t\hat m\ge\gamma\}$ in the $d_t$-tube of radius $F_0\sqrt t$
($F_0=2\exp(1)C_3C_5$) around the curve $\Gamma_i\subset
B_0(p_i,3r_i/2)$ of initial length
$\le Cr_i$. Choose $h_3=h_3(L,A,v',\gamma,\eta,\delta)\in(0,1/2]$ with $C_3\sqrt{h_3}<\hat r$
and $2h_3\le h_1(L,A,F_0)$; taking $h_2=2\min(h_3,r_i^2/C_7)$ in
\eqref{eq:curve-tube} bounds the integral of $(\hat\lambda_1/t)\one_{\{t\hat m\ge\gamma\}}$
on that intersected neck region over $(0,\min(h_3,r_i^2/C_7)]$ by
$C_{A,F_0}r_i$. Every retained piece lies in $B_0(p_i,r_i)$ ($r_i<1$),
where $|B_0(p_i,r_i)|_0\le Cr_i^3$ by initial Bishop--Gromov comparison
($\Ric_{g_j(0)}\ge-g_j(0)$). When $r_i^2/C_7<t<h_3$, Lemma~\ref{lem:cutoff}\textup{(ii)} implies
$|B_0(p_i,r_i)|_t\le\exp(3)|B_0(p_i,r_i)|_0\le Cr_i^3$, so integrating $\hat\lambda_1/t\le C_A/t^2$
over $(r_i^2/C_7,h_3)$ contributes at most $C_AC_7r_i$. {Finally, we sum
$\sum_ir_i\le C_4\hat r$ over the boundedly
many balls $B_0(\hat p,\hat r)$ and use $\hat\lambda_1/t\le C_A/h_3^2$ and $|D_L|_t\le C_L$ on
$[h_3,1]$ to obtain \eqref{eq:large-curv}.}
\end{proof}

\section{Heat estimates for normalized Ricci tensors and slab comparison}\label{sec:caloric}

{To estimate $m\lambda_1$ without an $L^2$ bound on $m$, we first bound $Qf$ for
functions $f$ homogeneous of degree one in a positive definite shift of the
Ricci endomorphism. On dyadic time slabs, we then compare positive semidefinite
test endomorphisms with solutions of $QW=0$.}

\begin{definition}\label{def:bracket}
{Assume Setting~\ref{set:flows}.} For an initial ball $D_L\subset U_j$ and a time
interval $\mathcal J\subset[0,1]$, define
\begin{equation}\label{eq:bracket}
 [f]=P^{-1}\int_{\mathcal J}\!\int_{D_L} f\,dV_t\,dt.
\end{equation}
Here $[f]\in[0,\infty]$ if $f\ge0$ is measurable, and $[f]\in\R$ if $f$ is
measurable and integrable on $\mathcal J\times D_L$ with respect to $dV_t\,dt$.
If $f$ is defined separately on each slab of a dyadic partition of $\mathcal J$,
then $[f]$ is the sum of the integrals \eqref{eq:bracket} over the individual
slabs. This sum lies in $[0,\infty]$ if $f\ge0$;
for signed $f$ we require $[|f|]<\infty$.
\end{definition}

The next lemma gives normalized $L^1$ bounds for a positive definite shift $S$
of the Ricci endomorphism, its trace $\sigma$, $H=S/\sigma$, and a smooth weight
$w_*$ measuring deviation from the $O(3)$-orbit $\mathcal O$ of
$\diag(0,1/2,1/2)$.

\begin{lemma}\label{lem:smooth-H}
{Assume Setting~\ref{set:flows} and Definitions~\ref{def:eigen}
and~\ref{def:bracket}. Set $\kappa_0=k+1/j$, $\kappa=k+\kappa_0$,
$S=R^p{}_q+\kappa\,\delta^p{}_q$, $\sigma=\tr S=m+3\kappa_0$, $H=S/\sigma$, and
$\beta=\lambda_1+\kappa_0$. Then for every fixed $D_L$, with brackets on
$\mathcal J=[0,1]$ and $D_L$,}
\begin{equation}\label{eq:H-bounds}
 \sup_{0\le t\le1}P^{-1}\int_{D_L}\sigma\,dV_t
 +\Bigl[\sigma(\beta+e)+|QS|+|Q\sigma|+\sigma|\nabla H|^2+\sigma|(I-2H)\nabla\log\sigma|^2\Bigr]
 \le C_L.
\end{equation}
There is a universal constant $C_8\ge1$ such that for every fixed $L'<\infty$
there are constants $0<\theta_j\le1$, depending on $j$ and $L'$, with the
following properties. Put
$w_*=\sigma(|H-2H^2|^2+\theta_j^2)^{1/2}$. Then $w_*$ is smooth and
nonnegative, with $\beta+e\le C_8w_*$ and $w_*\le C\sigma$. On every fixed $D_L$
admitting a cutoff from Lemma~\ref{lem:cutoff}\textup{(i)} supported in
$D_{L'}$, in particular when $L+2+C_1\sqrt A\le L'$,
\begin{equation}\label{eq:weight-budget}
 \bigl[\sigma w_*+|Qw_*|\bigr]\le C_L.
\end{equation}
\end{lemma}

\begin{proof}
The slice bound on $\sigma$ and the bound on $[\sigma(\beta+e)]$ follow directly from
\eqref{eq:mass} and Lemma~\ref{lem:cutoff}(ii). In an orthonormal eigenframe
of $R^p{}_q$ with unshifted eigenvalues $(\mu_1,\mu_2,\mu_3)=(\lambda_1-k,\lambda_2-k,\lambda_3-k)$,
\eqref{eq:frame-reaction} in Lemma~\ref{lem:mass} shows that $QS$ has diagonal
entry $(\mu_2-\mu_3)^2-\mu_1^2-\kappa R$ in the $\mu_1$-direction, and cyclically in the
other two directions. For every $y\in\R$, the unshifted quadratic reactions
$(\mu_2-\mu_3)^2-\mu_1^2$, $(\mu_1-\mu_3)^2-\mu_2^2$, and $(\mu_1-\mu_2)^2-\mu_3^2$ all vanish at
$(0,y,y)$. With $\bar\lambda=(\lambda_2+\lambda_3)/2$, the triples $(\mu_1,\mu_2,\mu_3)$ and
$(0,\bar\lambda,\bar\lambda)$ differ in maximum norm by at most $\lambda_1+e+k$. {Also,
$|\mu_1|,|\mu_2|,|\mu_3|,\bar\lambda\le m+k$. Factoring differences of squares between the two
triples bounds each unshifted reaction in
magnitude by $C(m+k)(\lambda_1+e+k)$. Since $|\kappa R|=\kappa|m-3k|\le3(m+k)\kappa$, it follows that
$|QS|\le C(m+k)(\lambda_1+e+k+\kappa)$. Hence \eqref{eq:mass} and
Lemma~\ref{lem:cutoff}\textup{(ii)} bound $[|QS|]$ on $[0,1]\times D_L$, and
taking the trace bounds $[|Q\sigma|]$.}

{As in \cite[proof of Lemma~3.2]{XCao}, differentiating the quotient
$|S|^2/\sigma=\sigma|H|^2$ in the moving frame gives}
\begin{equation}\label{eq:ricci-quotient}
 Q\bigl(|S|^2/\sigma\bigr)=2H:QS-|H|^2Q\sigma-2\sigma|\nabla H|^2.
\end{equation}
We integrate \eqref{eq:ibp-time} over $[0,1]$ for $|S|^2/\sigma$ and a cutoff
from Lemma~\ref{lem:cutoff} equal to $1$ on $D_L$ and supported in a larger
ball, and substitute \eqref{eq:ricci-quotient}. Since $0\le|S|^2/\sigma\le\sigma$ and
$|H|\le1$, the remaining terms are at most $C_LP$, so
$[\sigma|\nabla H|^2]\le C_L$. Finally, put
$\mathcal D=\sigma I-2S=(R\,\delta^p{}_q-2R^p{}_q)+\kappa\,\delta^p{}_q$. By the
contracted Bianchi identity, $\mathcal D$ is divergence-free, so
$0=\diver(\sigma(I-2H))=(I-2H)\nabla\sigma-2\sigma\diver H$. Hence
$(I-2H)\nabla\log\sigma=2\diver H$. Since $|\diver H|\le C|\nabla H|$, this
completes \eqref{eq:H-bounds}.

{Let $\mathcal S_1$ be the compact set of positive semidefinite symmetric
$3\times3$ matrices of trace $1$, and let $\mathcal O\subset\mathcal S_1$ be
the $O(3)$-orbit of $\diag(0,1/2,1/2)$. Since $y-2y^2$ vanishes only at $0$
and $1/2$, $\mathcal O$ is the zero set of $H-2H^2$ on $\mathcal S_1$. These
roots are simple and the eigenvalues of $H$ are $\beta/\sigma$ and
$1/2+(-\beta\pm e)/(2\sigma)$, so $|H-2H^2|$ is comparable to $(\beta+e)/\sigma$ near $\mathcal O$. Both
quantities are continuous on $\mathcal S_1$ and positive on the compact
complement of an open neighborhood of $\mathcal O$, so they are comparable on
all of $\mathcal S_1$. For each fixed $j$, $\sigma$ is smooth on
$[0,1]\times\overline D_{L'}$ down to $t=0$, so we may choose $0<\theta_j\le1$,
depending on $j$ and $L'$, with
$\theta_jP^{-1}\int_0^1\int_{D_{L'}}\sigma^2\,dV_t\,dt\le1/j$; no uniform bound
on $[\sigma^2]$ is needed. Then
$w_*=\sigma(|H-2H^2|^2+\theta_j^2)^{1/2}$ satisfies $\beta+e\le C_8w_*$ and
$w_*\le C\sigma$ for a universal constant $C_8\ge1$. Since
$w_*\le\sigma|H-2H^2|+\theta_j\sigma\le C(\beta+e)+\theta_j\sigma$,
\eqref{eq:H-bounds} and the choice of $\theta_j$ give $[\sigma w_*]\le C_L$ on
every fixed $D_L\subset D_{L'}$.}

{Let $F$ be an $O(3)$-invariant scalar or $O(3)$-equivariant matrix function,
smooth on an open neighborhood of $\mathcal S_1$. In the chain rule for
$\mathcal L$ in moving frames, the first-order cross terms in $\nabla\sigma$ and
$\nabla H$ cancel, so}
\begin{equation}\label{eq:chain-H}
 Q\bigl(\sigma F(H)\bigr)=F(H)Q\sigma+F'(H)[QS-HQ\sigma]-\sigma\sum_{p=1}^3 F''(H)[\nabla_pH,\nabla_pH].
\end{equation}
{Put $\mathcal F(H)=H-2H^2$ and $\alpha_*(H)=(|\mathcal F(H)|^2+\theta_j^2)^{1/2}$,
so $w_*=\sigma\alpha_*(H)$. The function
$\mathcal F\mapsto(|\mathcal F|^2+\theta_j^2)^{1/2}$ has differential of norm at
most $1$ and, by Cauchy--Schwarz, nonnegative Hessian. Since $\mathcal F$ and its first two differentials are bounded on
$\mathcal S_1$, we obtain $\alpha_*(H)\le C$, $|\alpha_*'(H)|\le C$, and
$\alpha_*''(H)\ge-CI$ (as a quadratic form on symmetric matrices) on
$\mathcal S_1$, all uniformly in $j$. Hence \eqref{eq:chain-H} with $F=\alpha_*$
gives $(Qw_*)_+\le C(|Q\sigma|+|QS|+\sigma|\nabla H|^2)$, and
\eqref{eq:H-bounds} bounds the bracket of the right-hand side on every fixed
ball $D_{L'}$. Let $0\le\chi\le1$ be a cutoff from Lemma~\ref{lem:cutoff} equal
to $1$ on $D_L$ and supported in $D_{L'}$. Since $0\le w_*\le C\sigma$,
\eqref{eq:ibp-time}, \eqref{eq:cutoff}, and the slice bound in
\eqref{eq:H-bounds} give $|\int_0^1\int\chi Qw_*\,dV_t\,dt|\le C_LP$.
Integrating $|Qw_*|=2(Qw_*)_+-Qw_*$ against $\chi$ yields
\eqref{eq:weight-budget}.}
\end{proof}

We need the following Hessian inequality for the heat equation on $\R^3$.

\begin{lemma}\label{lem:flat-hess}
Let $0\le s_0<s_1<1$, and let $u$ and $\widehat W$ be smooth on
$(s_0,1]\times\R^3$, where $u\ge0$ and $\widehat W$ takes values in positive
semidefinite symmetric $3\times3$ matrices. Assume $(\partial_\tau-\Delta_{\R^3})u=0$ and,
entrywise, $(\partial_\tau-\Delta_{\R^3})\widehat W=0$, with derivatives at
$\tau=1$ taken from the left. Then at $(1,0)$,
\begin{equation}\label{eq:flat-hess-lemma}
 \widehat W:\nabla^2u+u\,\partial_p\partial_q\widehat W^{pq}
 -2\partial_pu\,\partial_q\widehat W^{pq}+\frac{u\tr\widehat W}{1-s_1}\ge0.
\end{equation}
\end{lemma}

\begin{proof}
{Let $G_\zeta(y)=(4\pi\zeta)^{-3/2}\exp(-|y|^2/(4\zeta))$ ($\zeta>0$). Widder's
theorem \cite[Theorem~6.2 and \S7]{ESC} for the generator
$\tfrac12\Delta_{\R^3}$ has no remainder term by~\S7. Rescaling time by $2$, we
get $f(\tau,\cdot)=G_{\tau-s_1}*f(s_1,\cdot)$ for every nonnegative solution $f$
of the heat equation on $(s_1,1)\times\R^3$ continuous at $\tau=s_1$. We apply
this to $u$ and to $\widehat W(\nu,\nu)$ for each constant $\nu\in\R^3$, and
polarize. For $s_1<\tau_0<\tau_+<1$ and $x$ in a compact set, the
derivatives of $G_{\tau_0-s_1}(x-y)$ up to second order are bounded by a
multiple of $G_{\tau_+-s_1}(-y)$. The representation at $(\tau_+,0)$ shows that
$G_{\tau_+-s_1}(-\,\cdot\,)$ is integrable against $u(s_1,\cdot)$ and
$\tr\widehat W(s_1,\cdot)$. Since $|\widehat W|\le\tr\widehat W$, we may
differentiate under the integral.}

{At $(\tau_0,0)$, the sum of the first three terms of \eqref{eq:flat-hess-lemma}
is a double integral over $y,y'\in\R^3$ whose integrand is the contraction of
$\widehat W(s_1,y')\ge0$ with the symmetric matrix}
\[
 \bigl(\nabla\log G_{\tau_0-s_1}(-y)-\nabla\log G_{\tau_0-s_1}(-y')\bigr)^{\otimes2}
 -\frac I{\tau_0-s_1},
\]
{multiplied by $u(s_1,y)G_{\tau_0-s_1}(-y)G_{\tau_0-s_1}(-y')\ge0$. Since the
square term is positive semidefinite, the integral is at least
$-u(\tau_0,0)\tr\widehat W(\tau_0,0)/(\tau_0-s_1)$. We conclude by letting
$\tau_0\uparrow1$, choosing $\tau_+\in(\tau_0,1)$ each time.}
\end{proof}

{On dyadic time slabs, we next compare a symmetric endomorphism $T\ge0$ with
solutions $W_s\ge0$ of $QW_s=0$ whose slice $L^1$ norms are $O(P)$. At small
$t\sigma$, flat blow-up limits give a Hessian lower bound. We normalize $\sigma$
by $\sigma(12t,x)$. When $\tr W_s(12t,x)>0$, we normalize $W_s$ by this trace;
otherwise $W_s$ vanishes on a parabolic cylinder about $x$ at earlier times.}

\begin{proposition}\label{prop:caloric}
{Assume Setting~\ref{set:flows}, Definition~\ref{def:eigen}, and
Definition~\ref{def:bracket}, with $\sigma$ as in Lemma~\ref{lem:smooth-H}.
Fix radii $L<\widehat L<\infty$ such that, for all sufficiently large $j$,
Lemma~\ref{lem:cutoff}\textup{(i)} provides a cutoff $\widehat\chi$ equal to $1$
on $D_{L+2}$, compactly supported in $D_{\widehat L}$, and satisfying
\eqref{eq:cutoff} with uniform constant $C_{L+2}$. For each such $j$, choose a
smooth compact domain $\Omega$ with
$\supp\widehat\chi\Subset\operatorname{int}\Omega$ and $\Omega\Subset D_{\widehat L}$.
Then $\overline{D_{L+1}}\subset\{\widehat\chi=1\}\subset\operatorname{int}\Omega$.}
Let $\Lambda>0$ be a constant independent of $j$, and let $T$ be a smooth symmetric
endomorphism satisfying on $[0,1]\times D_{\widehat L}$
\begin{equation}\label{eq:test-tensor-bounds}
 0\le T\le\Lambda\sigma I,\qquad \bigl[|QT|+\sigma\tr T\bigr]\le\Lambda.
\end{equation}
Fix $0<\varepsilon<1/16$. For $0<h<1/48$, partition $(0,h]$ into the dyadic
slabs $(s,2s]$, $s=h2^{-i-1}$ ($i\ge0$). For all sufficiently large $j$, the
following holds for every such $h$ and every such slab. On the closed cylinder
$[\varepsilon s,24s]\times\Omega$, there exists a smooth symmetric endomorphism
$W_s\ge0$ solving $QW_s=0$. It satisfies $W_s(\varepsilon s)=T(\varepsilon s)$ on a
neighborhood of $\supp\widehat\chi$ and $\sup_{\varepsilon s\le u\le24s}\int_\Omega\tr
W_s(u)\,dV_u\le C_{\widehat L,\Lambda}P$, where $C_{\widehat L,\Lambda}>0$ depends
only
on $\widehat L,\Lambda,\lambda,v,A$. For the unique slab $s<t\le2s$ and $x\in D_L$
(so that $12s<12t\le24s$), set $W(t,x)=W_s(t,x)$ and put
\begin{equation}\label{eq:future-normalizers}
 Y=\sigma(12t,x),\qquad Z=\tr W_s(12t,x).
\end{equation}
On $D_L$, there exists a threshold $h_0=h_0(L,\widehat
L,A,\varepsilon)\in(0,1/48)$. Write $C_\varepsilon>0$ for a constant depending only
on $\varepsilon,L,\widehat L$, $C_{L+2}$ of Lemma~\ref{lem:cutoff}\textup{(i)},
$\lambda,v,A$, and $\Lambda$. Here $C_\varepsilon$ is
independent of $j$ and of the individual choices of $\widehat\chi$ and $\Omega$, and
may change from line to line. Brackets of slab-dependent quantities are
integrated on their own slabs $(s,2s]$ over $D_L$ and summed over $s$. For all
$0<h\le h_0$,
\begin{equation}\label{eq:B-replace}
 \sum_s P^{-1}\sup_{\varepsilon s\le u\le24s}\int_{D_L}|W_s(u)-T(u)|\,dV_u
 \le C_\varepsilon,\qquad
 [YZ]\le C_\varepsilon.
\end{equation}
At every $(t,x)\in(0,h]\times D_L$ ($0<h\le h_0$, on the slab $s<t\le2s$),
\begin{equation}\label{eq:MZ-derivs}
 \begin{split}
 \sigma+\sqrt t|d\sigma|+t|d\sigma|^2/\sigma+t|\nabla^2\sigma|&\le C_\varepsilon Y,\\
 |W|+\sqrt t|\nabla W|+t|\nabla^2W|&\le C_\varepsilon Z.
 \end{split}
\end{equation}
{For every $\gamma>0$, the chosen sequence of flows, cutoffs, domains, and
endomorphisms has a constant $\rho=\rho(j,h,\gamma,\varepsilon)\ge0$, depending
also on $(L,\widehat L,C_{L+2},\lambda,v,A,\Lambda)$ and independent of $(t,x)$,
with
$\lim_{\gamma\downarrow0}\limsup_{h\downarrow0}\limsup_{j\to\infty}\rho=0$ at
fixed $\varepsilon$. For $0<h\le h_0$ and every $(t,x)\in(0,h]\times D_L$ with
$t\sigma(t,x)\le\gamma$,}
\begin{equation}\label{eq:caloric-hess}
 \begin{split}
 t^2|\nabla^2\sigma|&\le\rho,\\
 t\bigl(W:\nabla^2\sigma+\sigma\nabla_p\nabla_qW^{pq}-2\langle d\sigma,\diver W\rangle\bigr)
 +\frac{\sigma\tr W}{1-2\varepsilon}&\ge-\rho YZ.
 \end{split}
\end{equation}
{Here indices are raised with $g_j(t)$, and $(\diver W)^p=\nabla_qW^{pq}$.}
\end{proposition}

\begin{proof}
{We enclose $\Omega$ in the interior of a smooth compact domain
$\Omega_1\Subset D_{\widehat L}$ and double $\Omega_1$ to a closed manifold
$\widehat\Omega$. Using a spatial cutoff compactly supported in the first copy,
we extend $g_j(u)$ from a neighborhood of $\Omega$ to a metric $\bar g$ on
$\widehat\Omega$ by interpolating to a fixed background metric. Put
$G=\tfrac12\bar g^{-1}\partial_u\bar g$ and $\bar R=-\tr G$, and pick a smooth
function $0\le\zeta_0\le1$ supported in $\operatorname{int}\Omega$ with
$\zeta_0=1$ near $\supp\widehat\chi$. On the fixed bundle
$S^2T^*\widehat\Omega$, consider
$(\partial_u-\Delta_{\bar g})\bar W=\bar R\bar W+\bar W(G\cdot,\cdot)+\bar W(\cdot,G\cdot)$
with initial value $\bar W(\varepsilon s)=\zeta_0\bar g(\varepsilon s)(T(\varepsilon s)\cdot,\cdot)$,
extended by zero. Relative to the background metric and connection, this is a smooth linear system with principal symbol $\bar g^{pq}\xi_p\xi_q I$
on the compact slab, so Huang's theorem \cite[Theorem~2.5]{Huang} provides a
smooth solution up to $24s$. For $a>0$ and $C_{\bar R}>\sup\bar R$ on the
slab, $\bar W+a\exp(C_{\bar R}(u-\varepsilon s))\bar g$ is positive
definite at $u=\varepsilon s$, and its reaction term at null vectors is the
positive form $a(C_{\bar R}-\bar R)\exp(C_{\bar R}(u-\varepsilon s))\bar g$.
Hamilton's tensor maximum principle \cite[Theorem~3.1]{And} shows that it
remains nonnegative, so $\bar W\ge0$ as $a\downarrow0$.}

{Let $W_s$ be $\bar W$ with one index raised by $\bar g$; thus $W_s\ge0$. In the
evolution of $\tr W_s$, the two $G$ terms cancel the derivative of $\bar g^{-1}$, so
$(\partial_u-\Delta_{\bar g})\tr W_s=\bar R\tr W_s$. Since
$\partial_u dV_{\bar g}=-\bar R\,dV_{\bar g}$, the integral of $\tr W_s$ over
$\widehat\Omega$ is constant. Near $\Omega$ we have $\bar R=R$ and
$\partial_u E_i=-GE_i$ for the moving frames $\{E_i\}$ of
Definition~\ref{def:eigen}. Hence $QW_s=0$ on $[\varepsilon s,24s]\times\Omega$,
and $W_s(\varepsilon s)=T(\varepsilon s)$ near $\supp\widehat\chi$. Since
$W_s\ge0$, $\int_\Omega\tr W_s(u)\,dV_u$ is at most this constant, which is
bounded by $C_{\widehat L,\Lambda}P$ via \eqref{eq:test-tensor-bounds} and \eqref{eq:H-bounds}.}

{Applying $Q$ to smooth convex approximations of the Hilbert--Schmidt norm of
$W_s-T$ and taking limits gives $Q|W_s-T|\le|QT|$ distributionally on
$[\varepsilon s,24s]\times\Omega$; also $|W_s-T|(\varepsilon s)=0$ on
$\supp\widehat\chi$. Testing against $\widehat\chi$ with \eqref{eq:ibp-time},
\eqref{eq:cutoff}, and the slice $L^1$ bounds on $T$ and $W_s$, we obtain}
\begin{equation}\label{eq:Es}
 \mathcal E_s:=P^{-1}\sup_{\varepsilon s\le u\le24s}\int_{D_L}|W_s(u)-T(u)|\,dV_u
 \le P^{-1}\int_{\varepsilon s}^{24s}\!\int_{\supp\widehat\chi}|QT|\,dV_u\,du+C_{L,\widehat L,\Lambda}\sqrt s.
\end{equation}
The intervals $[\varepsilon s,24s]$ ($s=h2^{-i-1}$) have finite overlap
depending only on $\varepsilon$, and $\sum_s\sqrt s\le C\sqrt h$, so summing
\eqref{eq:Es} over $s$ gives the first bound in \eqref{eq:B-replace}.
For $t\in(s,2s]$, $|R|\le C_A/u$ on $[t,12t]$ makes $dV_t$ and
$dV_{12t}$ comparable up to a factor $C_A$. Since
$Y=\sigma(12t)\le C_A/t$ and $\int_s^{2s}dt/t=\log2$, replacing $Z=\tr W_s(12t)$ by
$\tr T(12t)$ in $[YZ]$ changes the sum by at most $C_A(\log2)\sum_s \mathcal E_s\le
C_\varepsilon$ via \eqref{eq:Es} and the first bound in \eqref{eq:B-replace}.
Substituting $u=12t\in(0,12h]\subset(0,1)$ bounds the remaining sum by
$(C_A/12)P^{-1}\int_0^{12h}\int_{D_L}\sigma(u)\tr T(u)\,dV_u\,du\le C_A\Lambda$ via
\eqref{eq:test-tensor-bounds} ($12h<1$, $D_L\subset D_{\widehat L}$), proving
$[YZ]\le C_\varepsilon$.

Fix $(t,x)\in(s,2s]\times D_L$ with $t\le h$. Put $\tilde g(\tau)=t^{-1}g_j(t\tau)$,
$\widetilde\sigma(\tau)=t\sigma(t\tau)$, and $\widetilde R^p{}_q(\tau)=tR^p{}_q(t\tau)$ for
$0<\tau\le12$. Fix $F_0\ge2$, $\mathcal J_0=[\tau_-,\tau_+]\subset(\varepsilon,5)$, and
$\tau'\in\mathcal J_0$, with $\tau'=1$ if $1\in\mathcal J_0$. By
Lemma~\ref{lem:cutoff}\textup{(ii)},
$B_{\tilde g(\tau')}(x,F_0)\subset B_{\tilde g(\tau)}(x,F'_0)$ for
$\tau\in[\tau_-,12]$, where $F'_0=(12/\tau_-)^{C_2A}F_0$. Put
$\widetilde F_0=r_0(A/\tau_-,12-\tau_+,12-\tau_-,F'_0)$ from
Lemma~\ref{lem:forward}, and choose $h_{F_0,\mathcal J_0}\in(0,1/48)$ with
$(\widetilde F_0+2+C_1\sqrt{12A})\sqrt{h_{F_0,\mathcal J_0}}<1$. If
$t\le h_{F_0,\mathcal J_0}$, the shrinking-balls estimate
\cite[Corollary~3.3, (3.5)]{ST} places the closed $\tilde g(\tau)$-balls of
radius $\widetilde F_0+1$ about $x$ in $D_{L+1}\subset\operatorname{int}\Omega$
for all $\tau\in[\tau_-,12]$.

On these balls, Lemma~\ref{lem:flows}\textup{(iv)} and
Lemma~\ref{lem:cutoff}\textup{(iv)}--\textup{(v)} give a uniform radius for
$\tilde g(\tau')$-normal coordinates and bound the scaled covariant derivatives
of the curvature. Hence, in small normal charts, Hamilton's coordinate
estimates \cite[proof of Theorem~4.1.2, Claim~1, and Lemma~4.1.4]{CZ} and the
flow equation show that $\tilde g^{pq}\partial_p\partial_q$ is uniformly
elliptic and bound all space and time derivatives of the coefficients
$\tilde g_{pq}$ on fixed interior boxes throughout $\mathcal J_0$. We write
$C_{\varepsilon,F_0,\mathcal J_0}$ for a constant depending only on $F_0$,
$\mathcal J_0$, and the quantities on which $C_\varepsilon$ depends, and in
particular not on $j$, $h$, or $(t,x)$.

{Since $\varepsilon s<\varepsilon t<t\tau$ and $12t\le24s$, \eqref{eq:forward}
with terminal time $12$ applies to the nonnegative heat supersolutions
$\widetilde\sigma$ and $\exp(3kt\tau)\tr W_s(t\tau)$. It bounds their integrals
over $B_{\tilde g(\tau')}(x,F_0)$ for $\tau\in\mathcal J_0$ by
$C_{\varepsilon,F_0,\mathcal J_0}tY$ and $C_{\varepsilon,F_0,\mathcal J_0}Z$,
respectively. Hence, if $Z=0$, then $W_s(t\tau)=0$ on these balls because $W_s\ge0$. Since
$Y>0$, set $f_1=\sigma(t\tau)/Y$; if $Z>0$, set also $f_2=\tr W_s(t\tau)/Z$.
Both have uniformly bounded spacetime $L^1$ norms on the coordinate
boxes and satisfy $(\partial_\tau-\widetilde\Delta)f\le C_{A,\varepsilon}f$ on
$\mathcal J_0$. Indeed, $f_1$ has source term $2|\widetilde\Ric|^2/(tY)$ with
$|\widetilde\Ric|\le C\min(A/\varepsilon,\widetilde\sigma)$, and $f_2$ has
potential $tR\le C_A/\varepsilon$. Since the coordinate Laplacian is uniformly
elliptic with bounded drift, the scalar mean-value estimate
\cite[Theorem~14, (4.13)]{GChen} with exponent $1$ for
$\exp(-C_{A,\varepsilon}\tau)f$ bounds the suprema of $f_1$ and $f_2$ on
interior boxes.}

{Since $|\widetilde R^p{}_q|+|t\kappa\,\delta^p{}_q|\le C\widetilde\sigma$ and
$|W_s|\le\tr W_s$, the supremum bounds for $f_1$ and $f_2$ bound
$\widetilde R^p{}_q/(tY)$, $(\kappa/Y)\delta^p{}_q$, and, when $Z>0$,
$W_s(t\tau)/Z$ on these boxes. By Lemma~\ref{lem:mass} and $QW_s=0$, each
satisfies a homogeneous linear system with principal part
$\tilde g^{pq}\partial_p\partial_q I$ and coefficients bounded in $C^\infty$.
Iterating the interior Schauder estimate for systems \cite[Theorem~2.2(I)]{DZ}
in space, with the equations for the time derivatives, bounds all
their derivatives on smaller boxes by their $L^2$ norms on larger ones, which the
supremum bounds control. The constants also depend on the order
and on the distance between the boxes. Taking the trace of the sum of the first
two tensors gives these bounds for $f_1$.}

{Take $F_0=2$ and $\mathcal J_0=[(1+\varepsilon)/2,2]$, and let
$h_0=h_{F_0,\mathcal J_0}$. For $0<h\le h_0$, the bounds above hold with
constant $C_\varepsilon$ on a fixed inner box about $(1,x)$. Write
$f_1(x)=f_1(1,x)$. Since $f_1\le C_\varepsilon$, we may enlarge $C_\varepsilon$
so that the geodesic from $x$ of length $C_\varepsilon^{-1}\sqrt{f_1(x)}$ in the
direction $-\widetilde\nabla f_1$ stays in the box. The Hessian bound for $f_1$
along it and $f_1\ge0$ at its endpoint give
$|\widetilde\nabla f_1|^2\le C_\varepsilon f_1$. Scaling back at $\tau=1$ proves
\eqref{eq:MZ-derivs}, trivially for $W$ when $Z=0$.}

{Suppose $j\to\infty$, $t\to0$, and $t\sigma(t,x)\to0$, with
$(t,x)\in(s,2s]\times D_L$. On the connected component of $x$ in the closed
double $\widehat\Omega$, consider $t^{-1}\bar g(t\tau)$ on the strip
$\varepsilon<\tau\le2$. At $\tau=1$, its ball of radius $t^{-1/4}$ about $x$
has radius $t^{1/4}\to0$ before rescaling. By \cite[Corollary~3.3, (3.5)]{ST},
the $g_j(t)$-ball of radius $t^{1/4}$ about $x$ is compactly contained in
$D_{L+1}$, where $\bar g=g_j$; hence it equals this $\bar g(t)$-ball. On these balls the Ricci flow equation therefore holds on
the whole strip, with $|\widetilde\Rm|\le A/\varepsilon$. Since
Lemma~\ref{lem:flows}\textup{(iv)} and Lemma~\ref{lem:cutoff}\textup{(iv)} bound
the injectivity radius at $x$ at $\tau=1$ uniformly from below, and
$t^{-1/4}\to\infty$, compactness \cite[Theorem~4.1.5]{CZ} yields a smooth
pointed subsequential limit $(M_\infty,g_\infty(\tau),o)$. It is complete at
$\tau=1$, hence on the whole strip by uniform equivalence of the metrics.}

{Since the scalar curvature $\widetilde R(\tau)=tR(t\tau)$ of $\tilde g(\tau)$
satisfies $\widetilde\sigma-\widetilde R=3t\kappa\to0$ ($\kappa=k+\kappa_0$,
$0\le k\le\kappa_0$), the scalar curvature $R_\infty$ of $g_\infty$ is the
limit of $\widetilde\sigma$, hence a nonnegative heat supersolution with
$R_\infty(1,o)=0$. Applying \eqref{eq:forward} at $(1,o)$ from arbitrary
earlier times in $(\varepsilon,1)$ and on arbitrary balls gives $R_\infty=0$ on
$(\varepsilon,1]$. By \eqref{eq:flow-bounds}, $\Ric_{\tilde g(\tau)}\ge-kt\,\tilde g(\tau)$ with
$kt\to0$, so also $\Ric_\infty\ge0$; in dimension three, $(M_\infty,g_\infty)$
is therefore stationary and flat on $(\varepsilon,1]$. By smooth convergence,
$t^2|\nabla^2\sigma|(t,x)\to0$ along every subsequence, hence along the
sequence. When $Z>0$, the interior estimates also give smooth subsequential
limits of $\sigma(t\tau)/Y$ and $W_s(t\tau)/Z$ on $M_\infty$, both solving the
heat equation up to time $1$. Indeed, in the scalar source term
$2|\widetilde\Ric|^2/(tY)$ the factor $|\widetilde\Ric|$ tends to zero, while
$|\widetilde\Ric|/(tY)\le C\sigma(t\tau)/Y$ stays locally bounded; for $W_s/Z$,
the potential and moving-frame terms vanish in the limit. By completeness and
the flat Jacobi equation, $\exp_o:T_oM_\infty\simeq\R^3\to M_\infty$
is a globally defined local isometry. Pulling the two limits back by $\exp_o$
gives the nonnegative $\widehat\sigma$ and positive semidefinite $\widehat W$ on
$(\varepsilon,1]\times\R^3$ required in Lemma~\ref{lem:flat-hess}, with the
limiting jets at $(1,0)$ (left-hand time derivatives at $\tau=1$).}

Applying Lemma~\ref{lem:flat-hess} with $s_0=\varepsilon$ and $s_1=2\varepsilon$
at $(1,0)$, we obtain
\begin{equation}\label{eq:flat-hess}
 \widehat W:\nabla^2\widehat\sigma+\widehat\sigma\partial_p\partial_q\widehat W^{pq}
 -2\partial_p\widehat\sigma\,\partial_q\widehat W^{pq}
 +\frac{\widehat\sigma\tr\widehat W}{1-2\varepsilon}\ge0.
\end{equation}
Let $X$ denote the left-hand side of the second inequality in
\eqref{eq:caloric-hess}. For $0<h\le h_0$, set
\begin{equation}\label{eq:E-rho}
 V=\{(t,x)\in(0,h]\times D_L:\ t\sigma(t,x)\le\gamma\},\qquad
 \rho=\max\Bigl\{\sup_V t^2|\nabla^2\sigma|,\
 \sup_{V\cap\{Z>0\}}\frac{\max(0,-X)}{YZ}\Bigr\},
\end{equation}
with empty suprema taken to be $0$. Both suprema are finite by
\eqref{eq:MZ-derivs} and Lemma~\ref{lem:cutoff}\textup{(v)}. On
$V\cap\{Z=0\}$, one has $W=0$ and $X=0$. {Hence \eqref{eq:caloric-hess} holds
on $V$. Suppose that, for $\rho$ as in \eqref{eq:E-rho}, the iterated limit in
Proposition~\ref{prop:caloric} did not vanish at fixed $\varepsilon$. A diagonal
argument would then give sequences
$\gamma\downarrow0$, $h\downarrow0$, $j\to\infty$, and points $(t,x)\in V$ at
which either $t^2|\nabla^2\sigma|(t,x)$ or, with $Z>0$, $\max(0,-X)/(YZ)$ stays
bounded away from $0$. Since $t\le h\to0$ and $t\sigma(t,x)\le\gamma\to0$, the first case contradicts $t^2|\nabla^2\sigma|(t,x)\to0$, and the
second contradicts \eqref{eq:flat-hess} at $(1,0)$.}
\end{proof}

\section{Vanishing of the mixed scalar term and proof of Theorem A}\label{sec:proof}

{To estimate $m\lambda_1$ on $\{t\sigma\le\gamma\}$, we multiply the
inequality of Proposition~\ref{prop:caloric} for $W$ by a cutoff
$\chi\vartheta(t\sigma)$ supported in $\{t\sigma\le\gamma\}$, integrate by parts in
space, and replace $W$ by a positive semidefinite test endomorphism $T$. We take
for $T$ a positive majorant minus a signed tensor that it dominates, and evaluate
the Hessian terms of both by a trace identity, Raychaudhuri's identity along the
least eigendirection of $R^p{}_q$, and the contracted Bianchi identity. The
resulting bound on $m\lambda_1$ also controls $\lambda_1^2$ and $e^2$ in the scalar reaction.
Integrating the time derivative of $\int\chi m\,dV_t$ proves Theorem~A.}

\begin{definition}\label{def:ostar}
{Let $X=X(j,h,\gamma,N,\varepsilon)$ be a quantity depending on integers
$j,N\ge1$ and on real numbers $h\in(0,1/48)$, $\gamma\in(0,1)$, and
$\varepsilon\in(0,1/16)$. We write $X=o(1)$ if}
\begin{equation}\label{eq:ostar}
 \limsup_{\varepsilon\downarrow0}\limsup_{N\to\infty}\limsup_{\gamma\downarrow0}
 \limsup_{h\downarrow0}\limsup_{j\to\infty}|X|=0.
\end{equation}
\end{definition}

{In particular, $X=o(1)$ whenever
$\limsup_{\gamma\downarrow0}\limsup_{h\downarrow0}\limsup_{j\to\infty}|X|\le
C\varepsilon+C_\varepsilon/N$, with $C>0$ independent of
$j,h,\gamma,N,\varepsilon$ and $C_\varepsilon>0$ independent of $j,h,\gamma,N$.}

{The following proposition shows that the normalized spacetime integral of $m\lambda_1$
vanishes on every fixed initial ball.}

\begin{proposition}\label{prop:mixed}
Under Setting~\ref{set:flows} and Definition~\ref{def:eigen}, for every fixed
$D_L$,
\begin{equation}\label{eq:mixed}
 P^{-1}\int_0^1\!\int_{D_L}m\lambda_1\,dV_t\,dt\longrightarrow0
 \qquad(j\to\infty).
\end{equation}
\end{proposition}

\begin{proof}
Set $L'=L+2+C_1\sqrt A$ and $\widehat L=L'+5+C_1\sqrt A$.
Fix cutoffs $\chi,\widehat\chi$ from
Lemma~\ref{lem:cutoff}\textup{(i)} with $\chi=1$ on $D_L$, $\supp\chi\subset
D_{L'}$, $\widehat\chi=1$ on $D_{L'+2}$, and $\supp\widehat\chi\subset D_{\widehat L-1}$. Fix
a smooth compact domain $\Omega$ satisfying
$\supp\widehat\chi\Subset\operatorname{int}\Omega$ and $\Omega\Subset D_{\widehat L}$.
Also, $D_{\widehat L}$ has a cutoff from Lemma~\ref{lem:cutoff}\textup{(i)}
supported in $D_{\widehat L+2+C_1\sqrt A}$,
so Lemma~\ref{lem:smooth-H} applies on $D_{\widehat L}$, with the lemma's radius $L'$ taken to be $\widehat L+2+C_1\sqrt A$. Since $L',\widehat L$ depend only on $(L,A)$,
constants from Proposition~\ref{prop:caloric} on $(D_{L'},D_{\widehat L})$ are written
$C_{L,\varepsilon,\Lambda}$ (or $C_{L,\varepsilon}$ when $\Lambda=C_L$). For fixed
$h\in(0,1/48)$, $[h,1]$ contributes $o(1)$ as $j\to\infty$ to \eqref{eq:mixed} since
$m,\lambda_1\le C_A/t$ and $|\supp\chi|_t\le C_L$. Throughout this proof, unless
another domain is explicitly stated, brackets $[\cdot]$ in \eqref{eq:bracket}
are taken on $(0,h]\times D_{L'}$. Put $\xi=t\sigma$; for $N\ge1$ and $0<\gamma<1$, composing a fixed cutoff on $[0,1]$
with $(\log(\xi/\gamma)+N)/N$ yields smooth $0\le\vartheta(\xi)\le1$ equal to
$1$ on $[0,\gamma\exp(-N)]$ and $0$ on $[\gamma,\infty)$, with
$|\xi\vartheta'(\xi)|\le C/N$. Its primitive $\Phi(\xi)=\int_0^\xi\vartheta(y)\,dy$
satisfies $0\le\Phi(\xi),\xi\vartheta(\xi)\le\gamma$.

Consider any smooth family $w=w_j$ chosen independently of
$h,\gamma,N,\varepsilon$ that satisfies $0\le w\le\Lambda\sigma$ and $[\sigma w+|Qw|]\le\Lambda$
on $[0,1]\times D_{\widehat L}$, with $\Lambda>0$ independent of
$j,h,\gamma,N,\varepsilon$. Apply
Proposition~\ref{prop:caloric} on $D_{L'}$ and $D_{\widehat L}$ to $T=wI$, giving
slab solutions $W_{w,s}$ and $W_w(t,x)=W_{w,s}(t,x)$ ($s<t\le2s$). Let
$Y=\sigma(12t,x)$ and $Z_w=\tr W_{w,s}(12t,x)$ be as in
\eqref{eq:future-normalizers},
and $\mathcal E_s$ as in \eqref{eq:Es}. For $0<h\le h_0(L',\widehat L,A,\varepsilon)$,
\eqref{eq:MZ-derivs} gives $\frac13\tr W_w(t,x)\le C_{L,\varepsilon,\Lambda}Z_w$ on
$D_{L'}$. Since $Y\le C_A/t$, \eqref{eq:Es} shows that replacing $w(t)$ in
$[wY]$ on $(0,h]\times D_{L'}$ by $\frac13\tr W_w(t)$ changes the slab sum by
at most $C_A(\log2)\sum_s \mathcal E_s$. Equations
\eqref{eq:B-replace}--\eqref{eq:MZ-derivs} on $D_{L'}$ therefore give, on
$(0,h]\times D_{L'}$,
\begin{equation}\label{eq:w-comp}
 [wY]+\bigl[tw|d\sigma|^2/\sigma\bigr]\le C_{L,\varepsilon,\Lambda}.
\end{equation}
In particular, \eqref{eq:w-comp} holds with constant $C_{L,\varepsilon}$ for
$w_*$ from Lemma~\ref{lem:smooth-H} by \eqref{eq:weight-budget}. Here
$Y=\sigma(12t,x)$ in \eqref{eq:future-normalizers} is independent of the chosen
tensor, while $Z$ depends on it.

Let $T=T_j$ be any smooth symmetric endomorphism family chosen independently
of $h,\gamma,N,\varepsilon$ that satisfies \eqref{eq:test-tensor-bounds} on
$[0,1]\times D_{\widehat L}$ with $\Lambda>0$ independent of
$j,h,\gamma,N,\varepsilon$. {We apply Proposition~\ref{prop:caloric} on $D_{L'}$ and $D_{\widehat L}$,
define}
\begin{equation}\label{eq:L-def}
 \mathcal I(T)=\bigl[\chi\,\vartheta(t\sigma)\,\bigl(4tT:\nabla^2\sigma+\sigma\tr T\bigr)\bigr],
\end{equation}
{and claim that $\mathcal I(T)_-=o(1)$. Indeed, we multiply the second inequality in \eqref{eq:caloric-hess} on
$D_{L'}$ by $\psi=\chi\vartheta(t\sigma)\ge0$, supported in
$\{t\sigma\le\gamma\}\cap D_{L'}$, and integrate over $D_{L'}$ on each slab of
$(0,h]$. Integration by parts in $p$ turns $\psi\sigma\nabla_p\nabla_qW^{pq}$ into
$-\psi\langle d\sigma,\diver W\rangle-\sigma\langle d\psi,\diver W\rangle$. Adding
the first term to $-2\psi\langle d\sigma,\diver W\rangle$ gives
$-3\psi(\nabla_p\sigma)\nabla_qW^{pq}$. Integrating this by parts in $q$ yields
$3\psi W:\nabla^2\sigma$; adding $\psi W:\nabla^2\sigma$, we obtain
$4\psi W:\nabla^2\sigma$. The remaining terms involve only $d\psi=\vartheta d\chi+\chi t\vartheta'd\sigma$ and
are bounded by
$C[t|d\psi|(|W||d\sigma|+\sigma|\nabla W|)]$. By \eqref{eq:MZ-derivs} on $D_{L'}$,
the part with $d\chi$ is at most $C_{L,\varepsilon,\Lambda}\sqrt h[YZ]$. Since
$|t\vartheta'(t\sigma)|\le C/(N\sigma)$, the part with $\vartheta'$ is at most}
\[
 \frac CN\Bigl[t|W||d\sigma|^2/\sigma+t|d\sigma||\nabla W|\Bigr]\le\frac{C_{L,\varepsilon,\Lambda}}N.
\]
{The right-hand side of \eqref{eq:caloric-hess} contributes at most $\rho[YZ]$.
On $\supp\psi$ we have $\sigma\le\gamma/t$ and, by \eqref{eq:caloric-hess},
$t|\nabla^2\sigma|\le\rho/t$. Hence, by \eqref{eq:Es} and \eqref{eq:B-replace},
replacing $W=W_s$ by $T$ in the Hessian and trace terms changes the slab sum by
at most $C(\rho+\gamma)\sum_s \mathcal E_s\le C_{L,\varepsilon,\Lambda}(\rho+\gamma)$.
Replacing $(1-2\varepsilon)^{-1}$ by $1$ in the trace term costs at most
$C\varepsilon[\psi\sigma\tr T]\le C\Lambda\varepsilon$, with $C,\Lambda$
independent of $(j,h,\gamma,N,\varepsilon)$. The ordered limit \eqref{eq:ostar}
now gives $\mathcal I(T)_-=o(1)$.}

{Let $w=w_j$ be a smooth family satisfying the hypotheses of \eqref{eq:w-comp},
including the independence of $w$ and $\Lambda$ from the parameters. Then
\eqref{eq:w-comp} holds on $(0,h]\times D_{L'}$, and we have the trace identity}
\begin{equation}\label{eq:trace-id}
 2\bigl[\chi t\vartheta w\Delta_t\sigma\bigr]+\bigl[\chi\vartheta\sigma w\bigr]=o(1).
\end{equation}
{Integrating $\frac d{dt}\bigl(P^{-1}\int\chi w\Phi(t\sigma)\,dV_t\bigr)$ on $(0,h]$
and moving $\Delta_tw$ by parts onto $\chi\Phi(t\sigma)$ yields the left side of
\eqref{eq:trace-id} plus the normalized spacetime integral of}
\[
 \chi\Phi Qw+\chi t\vartheta wQ\sigma+\chi\xi\vartheta Rw
 +\chi t^2\vartheta'w|d\sigma|^2+w\Phi\Delta_t\chi
 +2t\vartheta w\langle d\chi,d\sigma\rangle.
\]
Because $0\le\Phi,\xi\vartheta\le\gamma$, $w\le\Lambda\sigma$, and $|R|\le C\sigma$, the
bounds $[|Qw|],[\sigma w]\le\Lambda$ on $[0,1]\times D_{\widehat L}$ and $[|Q\sigma|]\le C_L$
on $[0,1]\times D_{L'}$ control the first three terms in absolute bracket by
$C_{L,\Lambda}\gamma$. Here $C_{L,\Lambda}>0$ depends only on $L,\Lambda,\lambda,v,A$. From
$|t^2\vartheta'|\le Ct/(N\sigma)$ and \eqref{eq:w-comp}, the $\vartheta'$ term has
absolute bracket at most $C_{L,\varepsilon,\Lambda}/N$. In absolute bracket, \eqref{eq:cutoff} and the slice $L^1$ bound on $\sigma$
control the $\Delta_t\chi$ term by $C_{L,\Lambda}\gamma\sqrt h$, and
Cauchy--Schwarz applied to $[tw|d\sigma|^2/\sigma]$ and $[t\sigma w]\le\Lambda h$ bounds the
$d\chi$ term by $C_{L,\varepsilon,\Lambda}\sqrt h$. On each individual smooth flow,
the $t=0$ boundary term vanishes because $\Phi(0)=0$, and the $t=h$ boundary
term is at most $C_{L,\Lambda}\gamma$ by $0\le\Phi\le\gamma$ and the slice bound
on $\sigma$, proving \eqref{eq:trace-id}.

Denote the eigenvalues of a symmetric $3\times3$ matrix $X$ by
$\lambda_1(X)\le\lambda_2(X)\le\lambda_3(X)$. Recall $\mathcal S_1=\{H\ge0,\ \tr H=1\}$
and the $O(3)$-orbit $\mathcal O\subset\mathcal S_1$ of $\diag(0,1/2,1/2)$ from
the proof of Lemma~\ref{lem:smooth-H}. The set
$\mathcal U=\{H\in\mathcal S_1:\ \lambda_2(H)-\lambda_1(H)>1/4\}$ is an
$O(3)$-invariant open neighborhood of $\mathcal O$ in $\mathcal S_1$. {On
$\{H\in\mathcal U\}$, the least eigenvalue $\lambda_1(H)=\beta/\sigma$ of $H$ is
simple with gap $>1/4$; let $V=n\otimes n$ be the orthogonal projector onto its
eigenspace, with $n$ a local unit eigenvector, and let $\Pi=I-V$. Quadratic
expressions in $n$ below do not depend on its sign. Let $f(H)$ be a smooth
$O(3)$-invariant function compactly supported in $\mathcal U$ with bounded value
and first differential. We claim that}
\begin{equation}\label{eq:axial-hess}
 \bigl|\bigl[\chi t\vartheta\sigma f(H)V:\nabla^2\sigma\bigr]\bigr|\le C_{L,f}\gamma,
\end{equation}
{where $C_{L,f}>0$ depends only on $L,\lambda,v,A$ and the $C^1$ norm of $f$.
Indeed, differentiating $Hn=\lambda_1(H)n$, projecting orthogonally to $n$, and
using $\lambda_2(H)-\lambda_1(H)>1/4$ on $\mathcal U$ yields
$|\nabla n|\le C|\nabla H|$. Since $\beta/\sigma\le1/3$, we have
$1-2\beta/\sigma\ge1/3$, hence $|n(\log\sigma)|\le3|(I-2H)\nabla\log\sigma|$. With
$a_n=\nabla_nn$, commuting covariant derivatives in $\diver(\nabla_nn)$ gives
Raychaudhuri's identity in divergence form,}
\begin{equation}\label{eq:raychaudhuri-div}
 \Ric(n,n)=\diver\bigl(a_n-(\diver n)n\bigr)+(\diver n)^2-\tr\bigl((\nabla n)^2\bigr).
\end{equation}
{We multiply \eqref{eq:raychaudhuri-div} by $\chi f(H)\Psi(t,\sigma)$, where
$\Psi(t,\sigma)=t\int_0^\sigma y\vartheta(ty)\,dy$ satisfies $0\le\Psi\le\gamma\sigma$
and $\partial_\sigma\Psi=t\sigma\vartheta(t\sigma)$.} Since $\Ric(n,n)=\beta-\kappa$,
\eqref{eq:H-bounds} and Lemma~\ref{lem:cutoff}\textup{(ii)} bound the brackets of
the $\Ric(n,n)$ term and the terms quadratic in $\nabla n$ by $C_{L,f}\gamma$. Upon integrating $\diver\bigl(a_n-(\diver n)n\bigr)$ by parts, the terms against $d(\chi f)$
have absolute bracket at most $C_{L,f}\gamma$ by $|df|\le C_f|\nabla H|$
($C_f=\|f'\|_\infty<\infty$), \eqref{eq:H-bounds}, and Cauchy--Schwarz. Since
$\xi\vartheta\le\gamma$, the $\sigma$-weighted $L^2$ bounds on $\diver n$ and
$n(\log\sigma)$ in \eqref{eq:H-bounds} likewise yield
$|[\chi ft\sigma\vartheta(\diver n)\,n(\sigma)]|\le C_{L,f}\gamma$, leaving
$|[\chi ft\sigma\vartheta a_n(\sigma)]|\le C_{L,f}\gamma$; writing
$V:\nabla^2\sigma=n(n(\sigma))-a_n(\sigma)$, we integrate $\chi ft\sigma\vartheta n(n(\sigma))$ by parts.
The terms with $t\sigma\vartheta n(\sigma)$ times $n(\chi f)$ or $\chi f\diver n$ are
bounded by $C_{L,f}\gamma$ as above, leaving $-\chi
ft(\vartheta+\xi\vartheta')n(\sigma)^2$. Here $|\vartheta+\xi\vartheta'|\le C$ is
supported on $\{\xi\le\gamma\}$ and $tn(\sigma)^2=\xi\sigma|n(\log\sigma)|^2\le\gamma
\sigma|n(\log\sigma)|^2$. Combining this with the bound on the $a_n(\sigma)$ term proves
\eqref{eq:axial-hess}, since all contracted terms are invariant under
$n\mapsto-n$ and extend smoothly by $0$ outside $\mathcal U$.

Here $\mathcal D=\sigma I-2S=2(\tfrac12R\,\delta^p{}_q-R^p{}_q)+\kappa\,\delta^p{}_q$ is a
constant shift of twice the divergence-free tensor
$\tfrac12R\,\delta^p{}_q-R^p{}_q$, which Hu tests against the gradient of a
function with a cutoff \cite[proof of Proposition~5.3]{Hu}. In dimension three, the eigenvalue of $\tfrac12R\,\delta^p{}_q-R^p{}_q$ on a unit
eigenvector of $R^p{}_q$ is the sectional curvature of the orthogonal plane, so
this tensor is positive exactly when the sectional curvature is positive
\cite[Theorem~8.1 and Corollary~8.2]{Ham82}. Testing
$\diver\mathcal D=0$ against $\chi\nabla\Phi(t\sigma)$ gives
\begin{equation}\label{eq:div-D}
 \bigl[\chi t\vartheta\mathcal D:\nabla^2\sigma\bigr]
 =-\bigl[\chi t^2\vartheta'\mathcal D(d\sigma,d\sigma)\bigr]-\bigl[t\vartheta\mathcal D(d\chi,d\sigma)\bigr].
\end{equation}
The second term on the right involves
$\mathcal D\nabla\sigma=\sigma^2(I-2H)\nabla\log\sigma$, and by the slice bound
$[t^2\vartheta^2\sigma^3]\le\gamma^2[\sigma]\le C_L\gamma^2h$ on $(0,h]$. Cauchy--Schwarz and \eqref{eq:H-bounds} therefore bound that second
term in absolute
value by $C_L\gamma\sqrt h$. Since $I-2H=(I-2H)^2+2(H-2H^2)$ and
$\sigma|H-2H^2|\le w_*$, we have $|\mathcal D(d\sigma,d\sigma)|\le\sigma|(I-2H)\nabla\sigma|^2+2w_*|d\sigma|^2$.
Because $|t^2\vartheta'|\le Ct/(N\sigma)$ and $t\sigma\le C_A$, \eqref{eq:H-bounds} and
\eqref{eq:w-comp} bound the first term on the right-hand side of
\eqref{eq:div-D} in magnitude by
$\frac{C_A}N\bigl([\sigma|(I-2H)\nabla\log\sigma|^2]+[tw_*|d\sigma|^2/\sigma]\bigr)\le C_{L,\varepsilon}/N$,
so $[\chi t\vartheta\mathcal D:\nabla^2\sigma]=o(1)$.

In the space of symmetric $3\times3$ matrices,
$\widetilde{\mathcal U}=\{X:\ \lambda_2(X)-\lambda_1(X)>1/4\}$ is an $O(3)$-invariant
open neighborhood of $\mathcal O$ with
$\widetilde{\mathcal U}\cap\mathcal S_1=\mathcal U$, and the least eigenvalue
$\lambda_{\min}(X)=\lambda_1(X)$ is simple with gap $>1/4$ on
$\widetilde{\mathcal U}$. {Fix a smooth $O(3)$-invariant cutoff $0\le\phi\le1$
on symmetric $3\times3$ matrices, equal to $1$ near $\mathcal O$ and compactly
supported in $\widetilde{\mathcal U}$. In place of the Gram-matrix determinant
weight of \cite[proof of Lemma~3.2]{JL}, we use $\det H$ directly.
The eigenvalues $0\le\lambda_1(H)\le\lambda_2(H)\le\lambda_3(H)$ of
$H\in\mathcal S_1$ satisfy $\lambda_1(H)=\beta/\sigma$, $\lambda_3(H)\ge1/3$,
and $\lambda_2(H)\lambda_3(H)\le1$. Hence
$\det H=\lambda_1(H)\lambda_2(H)\lambda_3(H)$ satisfies}
\begin{equation}\label{eq:det-bounds}
 \frac13(\beta/\sigma)^2\le\det H\le\beta/\sigma.
\end{equation}
{Since $\lambda_1(X)+\lambda_3(X)-\lambda_2(X)$ is continuous and nonnegative on
$\mathcal S_1$ with zero set $\mathcal O$, it has a positive lower bound on
$\supp(1-\phi)\cap\mathcal S_1$. At $X=H$ it equals $(\beta+e)/\sigma$, so
$(1-\phi(H))\sigma\le C(\beta+e)$. Writing $\phi=\phi(H)$, we obtain from
\eqref{eq:H-bounds} on $[0,1]\times D_{\widehat L}$}
\begin{equation}\label{eq:off-orbit}
 \bigl[(1-\phi)\sigma^2\bigr]\le C\bigl[\sigma(\beta+e)\bigr]\le C_L.
\end{equation} {Set $w_0=(1-\phi)\sigma(1-2\det H)$, $w_1=\phi w_*$, and}
\begin{equation}\label{eq:majorant-pair}
 \widetilde{\mathcal D}=\mathcal D-\sigma\phi(1-2\beta/\sigma)V=(1-\phi)\mathcal D+\phi\Pi\mathcal D\Pi,
 \qquad \mathcal A=w_0I+C_8w_1\Pi,
\end{equation}
{where $C_8$ is the universal constant of Lemma~\ref{lem:smooth-H}; the second
equality uses $\mathcal D=\sigma(1-2\beta/\sigma)V+\Pi\mathcal D\Pi$ on
$\{H\in\mathcal U\}$.} On $\widetilde{\mathcal U}$, $\lambda_{\min}$ (equal to $\beta/\sigma=\tr(HV)$ on
$\mathcal S_1$) and the orthogonal projectors $V$ and $\Pi=I-V$ are smooth, so
products of $\phi$ with $V$, $\Pi$, or $(1-2\lambda_{\min})V$ extend smoothly
by zero outside $\widetilde{\mathcal U}$. Since $\det H\le\beta/\sigma$ by
\eqref{eq:det-bounds} and $\beta/\sigma\le1/3$, we also have
$0\le w_0\le(1-\phi)\sigma$ and $S-\sigma\det H\,I\ge0$. Using $\sigma I-\mathcal D=2S$ and Lemma~\ref{lem:smooth-H} to bound the eigenvalues
$\beta\pm e$ of $\Pi\mathcal D\Pi$ on $\operatorname{im}\Pi$ by
$\beta+e\le C_8w_*$, we obtain from \eqref{eq:majorant-pair}
\begin{equation}\label{eq:majorant-order}
 \mathcal A-\widetilde{\mathcal D}=2(1-\phi)\bigl(S-\sigma\det H\,I\bigr)
 +\phi\,\bigl(C_8w_*\Pi-\Pi\mathcal D\Pi\bigr)\ge0.
\end{equation}
Recall from the proof of Lemma~\ref{lem:smooth-H} that $w_*=\sigma\alpha_*(H)$
with $\alpha_*(H)=(|\mathcal F(H)|^2+\theta_j^2)^{1/2}$ and
$\mathcal F(H)=H-2H^2$, so $\alpha_*(H)\le C$ and $|\alpha_*'(H)|\le C$ on
$\mathcal S_1$, uniformly in $j$. {For $F=\phi$ or $F=\phi\Pi$, subtracting $F$
times \eqref{eq:chain-H} for $\alpha_*$ from \eqref{eq:chain-H} for $\alpha_*F$
cancels the $\alpha_*''(H)$ terms, leaving}
\begin{equation}\label{eq:weight-product}
 \bigl|Q(w_*F)-F\,Qw_*\bigr|\le C_F\bigl(|QS|+|Q\sigma|+\sigma|\nabla H|^2\bigr),
\end{equation}
{where $C_F>0$ depends only on the $C^2$ norm of $F$ on $\mathcal S_1$. Hence \eqref{eq:H-bounds} and \eqref{eq:weight-budget} control
$[|Q(\phi w_*)|]$ and $[|Q(\phi w_*\Pi)|]$ on $[0,1]\times D_{\widehat L}$.}
None of $w_0,w_1,\mathcal A,\widetilde{\mathcal D}$ depends on $(h,\gamma,N,\varepsilon)$, and
$\mathcal A-\widetilde{\mathcal D}$ in \eqref{eq:majorant-order} satisfies
\eqref{eq:test-tensor-bounds} on $[0,1]\times D_{\widehat L}$ with
$\Lambda=C_L$ independent of $(j,h,\gamma,N,\varepsilon)$. Indeed, $0\le S-\sigma\det H\,I\le\sigma I$, $-\sigma I\le\mathcal D\le\sigma I$,
and $w_*\le C\sigma$ imply $0\le\mathcal A-\widetilde{\mathcal D}\le C\sigma I$.
Since $\tr(\Pi\mathcal D\Pi)=2\beta\ge0$, the bounds on $[(1-\phi)\sigma^2]$ and
$[\sigma w_*]$ in \eqref{eq:off-orbit} and \eqref{eq:weight-budget} give
$[\sigma\tr(\mathcal A-\widetilde{\mathcal D})]\le C_L$. {Finally,
\eqref{eq:chain-H} and \eqref{eq:H-bounds} bound $[|Q(w_0I)|]$ and
$[|Q\widetilde{\mathcal D}|]$, and \eqref{eq:weight-product} and \eqref{eq:weight-budget} bound
$[|Q(C_8w_1\Pi)|]$, so $[|Q(\mathcal A-\widetilde{\mathcal D})|]\le C_L$. Likewise $0\le w_0,w_1\le C\sigma$
and $[\sigma w_0+|Qw_0|]+[\sigma w_1+|Qw_1|]\le C_L$ on $[0,1]\times D_{\widehat L}$ via
\eqref{eq:chain-H}, \eqref{eq:H-bounds}, \eqref{eq:off-orbit}, \eqref{eq:weight-budget},
and \eqref{eq:weight-product}. Thus
\eqref{eq:trace-id} applies to $w_0$ and $w_1$.}

{By \eqref{eq:majorant-pair} and \eqref{eq:trace-id}, $\mathcal I(w_0I)=[\psi
\sigma w_0]+o(1)$. Since $\tr\Pi=2$ on $\supp\phi$ and $f(H)=w_1/\sigma=\phi\alpha_*$
has uniformly bounded value and first differential on $\mathcal S_1$,
\eqref{eq:axial-hess} gives $\mathcal I(w_1\Pi)=-4[\psi
tw_1V:\nabla^2\sigma]+o(1)=o(1)$. Hence $\mathcal I(\mathcal A)=[\psi
\sigma w_0]+o(1)$. By
$[\psi t\mathcal D:\nabla^2\sigma]=o(1)$ from \eqref{eq:div-D} and \eqref{eq:axial-hess}
with $f(H)=\phi(1-2\beta/\sigma)$, we have $[\psi t\widetilde{\mathcal D}:\nabla^2\sigma]=o(1)$.
Extend the linear expression $\mathcal I$ in \eqref{eq:L-def} to signed
endomorphisms.} Since $\tr\widetilde{\mathcal D}=(1-\phi)\sigma+2\phi\beta$ in
\eqref{eq:majorant-pair} gives $\tr\widetilde{\mathcal D}-w_0=2\phi\beta+2(1-\phi)\sigma\det H$
and $\mathcal I(\mathcal A-\widetilde{\mathcal D})_-=o(1)$ by
\eqref{eq:majorant-order}, we obtain
\[
 \begin{aligned}
 0\le2[\psi\phi\sigma\beta]+2[\psi(1-\phi)\sigma^2\det H]
 &=\bigl[\psi\sigma(\tr\widetilde{\mathcal D}-w_0)\bigr]\\
 &=\bigl(\mathcal I(\mathcal A)-[\psi\sigma w_0]\bigr)
 -4[\psi t\widetilde{\mathcal D}:\nabla^2\sigma]\\
 &\quad-\mathcal I(\mathcal A-\widetilde{\mathcal D})\le o(1).
 \end{aligned}
\]
Hence $[\psi\phi\sigma\beta]+[\psi(1-\phi)\sigma^2\det H]=o(1)$. By Cauchy--Schwarz,
\eqref{eq:det-bounds}, $\psi\le1$, and \eqref{eq:off-orbit} (since
$(0,h]\times D_{L'}\subset[0,1]\times D_{\widehat L}$),
\[
 [\psi(1-\phi)\sigma\beta]^2
 \le[\psi(1-\phi)\sigma^2]\,\bigl[\psi(1-\phi)\sigma^2(\beta/\sigma)^2\bigr]
 \le3C_L[\psi(1-\phi)\sigma^2\det H]=o(1).
\]
Adding the two nonnegative parts $[\psi\phi\sigma\beta]=o(1)$ and
$[\psi(1-\phi)\sigma\beta]=o(1)$ proves $[\chi\vartheta\sigma\beta]=o(1)$.

For fixed $N,\gamma,\varepsilon$, since $\xi=tm+3\kappa_0t$ and $\kappa_0\to0$, for
all sufficiently large $j$ the support of $1-\vartheta(\xi)$ on $(0,h]$ lies in
$\{tm\ge\gamma\exp(-N)/2\}$, where $m\lambda_1\le C_A\lambda_1/t$. By \eqref{eq:large-curv}, the
normalized integral of $\chi(1-\vartheta)m\lambda_1$ on $(0,h]$ tends to $0$ as
$j\to\infty$. On $[0,1]$, the normalized integral of
$\sigma\beta-m\lambda_1=\kappa_0m+3\kappa_0\lambda_1+3\kappa_0^2$ tends to $0$ as $j\to\infty$ by
\eqref{eq:mass} and Lemma~\ref{lem:cutoff}(ii). At each fixed $h>0$, the
interval $[h,1]$ contributes $o(1)$ as $j\to\infty$. Because the nonnegative quantity
$P^{-1}\int_0^1\int\chi m\lambda_1\,dV_t\,dt$ is independent of $h,\gamma,N,\varepsilon$,
taking $\limsup_{j\to\infty}$ followed by the remaining outer limits in
\eqref{eq:ostar} proves \eqref{eq:mixed}.
\end{proof}

The mixed estimate also gives the two square estimates for the scalar reaction.

\begin{corollary}\label{cor:l2}
Under Setting~\ref{set:flows} and Definition~\ref{def:eigen}, for every fixed
$D_L$,
\begin{equation}\label{eq:l2}
 P^{-1}\int_0^1\!\int_{D_L}(\lambda_1^2+e^2)\,dV_t\,dt\longrightarrow0
 \qquad(j\to\infty).
\end{equation}
\end{corollary}

\begin{proof}
Since $0\le3\lambda_1\le m$, one has $\lambda_1^2\le\tfrac13m\lambda_1$. By \eqref{eq:mixed}, $P^{-1}\int_0^1\int_{D_{L'}}\lambda_1^2\,dV_t\,dt\to0$ on every
fixed ball $D_{L'}$, and hence on $D_L$. We pick a cutoff $\chi$ from
Lemma~\ref{lem:cutoff}\textup{(i)} equal to $1$ on $D_L$ and compactly
supported in a fixed ball $D_{L'}$ ($L<L'<\infty$). Take the smooth function $z$ on $[0,1]\times D_{L'}$ from Lemma~\ref{lem:mass}
and \eqref{eq:z-Z}, where $\lambda_1\le z\le\lambda_1+1/j$;
omitting $2k\lambda_1+2k^2\ge0$ from $q_1$ in
\eqref{eq:rayleigh} shows via \eqref{eq:z-Z} that
$Qz\ge e^2-\lambda_1^2-km-1/j$ on $[0,1]\times D_{L'}$. Integrating against
$\chi$ by \eqref{eq:ibp-time} and dropping $-\int\chi z(0)\,dV_0\le0$ gives
\[
 \int_0^1\!\int\chi e^2\,dV_t\,dt
 \le\int\chi z(1)\,dV_1
 +\int_0^1\!\int\Bigl(|\Delta_t\chi|z+\chi(\lambda_1^2+km+1/j)\Bigr)\,dV_t\,dt.
\]
{The right-hand side is $o(P)$ as $j\to\infty$ by \eqref{eq:z-cutoff-o}, the
$\lambda_1^2$ bound on $D_{L'}$, \eqref{eq:mass} with $k=k_j\to0$, and the volume
bound of Lemma~\ref{lem:cutoff}\textup{(ii)}. Since
$\chi=1$ on $D_L$, this proves \eqref{eq:l2}.}
\end{proof}

\begin{proof}[Proof of Theorem~A]
{Suppose Theorem~A fails, and adopt Setting~\ref{set:flows} and
Definition~\ref{def:eigen}. Put $J=mR-2|\Ric|^2$; from $\lambda_2+\lambda_3=m-\lambda_1$, $\lambda_3-\lambda_2=e$,
$|\Ric|^2=\lambda_1^2+((m-\lambda_1)^2+e^2)/2-2km+3k^2$, and $mR=m(m-3k)$, we find}
\begin{equation}\label{eq:J-id}
 J=2m\lambda_1-3\lambda_1^2-e^2+km-6k^2.
\end{equation}
{Combined with Lemma~\ref{lem:cutoff}\textup{(ii)},
Proposition~\ref{prop:mixed}, and Corollary~\ref{cor:l2}, \eqref{eq:J-id}
yields on every fixed $D_L$}
\begin{equation}\label{eq:J-decay}
 P^{-1}\int_0^1\!\int_{D_L}|J|\,dV_t\,dt\longrightarrow0
 \qquad(j\to\infty).
\end{equation}

{Take a cutoff $\chi$ from Lemma~\ref{lem:cutoff} equal to $1$ on $D_1$, and put
$\mathcal M_j(t)=P_j^{-1}\int\chi m\,dV_t$. Then $\mathcal M_j(0)\ge1$ by
\eqref{eq:init-mass}. Since $\mathcal Lm=2|\Ric|^2$, we have $Qm=-J$, so
integrating \eqref{eq:ibp-time} over $[0,h]$ for any fixed $0<h\le1$ gives}
\begin{equation}\label{eq:final-balance}
 \mathcal M_j(0)=\mathcal M_j(h)+P_j^{-1}\int_0^h\!\int\bigl(\chi J-m\Delta_t\chi\bigr)\,dV_t\,dt.
\end{equation}
{Denote by $C_{\lambda,v}>0$ a constant depending only on $\lambda$ and $v$
(independent of $j$ and $h$) that may increase from line to line. At fixed
$h\in(0,1]$, $m(h)\le C_A/h$ and $|\supp\chi|_h\le C_{\lambda,v}$, so
$\mathcal M_j(h)\to0$ as $j\to\infty$. Also,
$P_j^{-1}\int_0^h\int\chi|J|\,dV_t\,dt\to0$ by \eqref{eq:J-decay} on a
ball $D_{L'}$ containing $\supp\chi$.} By
\eqref{eq:cutoff} and \eqref{eq:mass},
\[
 P_j^{-1}\int_0^h\!\int m|\Delta_t\chi|\,dV_t\,dt
 \le C_{\lambda,v}\int_0^h t^{-1/2}\,dt=2C_{\lambda,v}\sqrt h.
\]
Letting $j\to\infty$ first in \eqref{eq:final-balance} gives
$1\le2C_{\lambda,v}\sqrt h$ for every fixed $h\in(0,1]$, a contradiction for
sufficiently small $h>0$. Hence $\int_{B_1(o)}|\Ric_g|_g\,dV_g\le C_{\lambda,v}$,
and dividing by $|B_1(o)|_g\ge v$ proves Theorem~A.
\end{proof}


\begin{thebibliography}{99}

\bibitem{And}
B.~Andrews, \emph{Pinching estimates and motion of hypersurfaces by curvature
functions}, J.\ reine angew.\ Math.\ \textbf{608} (2007), 17--33;
arXiv:math/0402311v1.

\bibitem{CZ}
H.-D.~Cao and X.-P.~Zhu, \emph{Hamilton--Perelman's proof of the Poincar\'e
conjecture and the geometrization conjecture}, arXiv:math/0612069v1, revised
version of the article in Asian J.\ Math.\ \textbf{10} (2006), 165--492.

\bibitem{XCao}
X.~Cao, \emph{Curvature pinching estimate and singularities of the Ricci flow},
arXiv:1010.6064v2.

\bibitem{CJN}
J.~Cheeger, W.~Jiang and A.~Naber, \emph{Rectifiability of singular sets of
noncollapsed limit spaces with Ricci curvature bounded below}, Ann.\ of Math.\
(2) \textbf{193} (2021), 407--538; arXiv:1805.07988v1 (page and equation
locators refer to arXiv:1805.07988v1).

\bibitem{CN13}
J.~Cheeger and A.~Naber, \emph{Lower bounds on Ricci curvature and quantitative
behavior of singular sets}, Invent.\ Math.\ \textbf{191} (2013), 321--339;
arXiv:1103.1819v4.

\bibitem{CN15}
J.~Cheeger and A.~Naber, \emph{Regularity of Einstein manifolds and the
codimension $4$ conjecture}, Ann.\ of Math.\ (2) \textbf{182} (2015),
1093--1165; arXiv:1406.6534v10.

\bibitem{CLF}
B.-L.~Chen and P.~G.~LeFloch, \emph{Injectivity radius of Lorentzian
manifolds}, Comm.\ Math.\ Phys.\ \textbf{278} (2008), 679--713;
arXiv:math/0612860v1.

\bibitem{GChen}
G.~Chen, \emph{Non-divergence parabolic equations of second order with critical
drift in Morrey spaces}, arXiv:1602.00819v1.

\bibitem{Col}
T.~H.~Colding, \emph{Ricci curvature and volume convergence}, Ann.\ of Math.\ (2) \textbf{145} (1997), 477--501.

\bibitem{CM}
A.~Cucinotta and A.~Mondino, \emph{On manifolds with almost non-negative Ricci
curvature and integrally-positive $k^{\mathrm{th}}$-scalar curvature}, Math.\
Ann.\ \textbf{394} (2026), Paper No.~49, 50~pp.

\bibitem{DA}
A.~d'Aspremont, \emph{Smooth optimization with approximate gradient}, SIAM J.\
Optim.\ \textbf{19} (2008), 1171--1183; arXiv:math/0512344v3.



\bibitem{DSS}
A.~Deruelle, F.~Schulze and M.~Simon, \emph{Initial stability estimates for
Ricci flow and three dimensional Ricci-pinched manifolds}, Duke Math.\ J.\
\textbf{174} (2025); arXiv:2203.15313v2.

\bibitem{DZ}
H.~Dong and H.~Zhang, \emph{Schauder estimates for higher-order parabolic
systems with time irregular coefficients}, Calc.\ Var.\ Partial Differential
Equations \textbf{54} (2015), 47--74; arXiv:1307.5013v1.

\bibitem{ESC}
N.~Eldredge and L.~Saloff-Coste, \emph{Widder's representation theorem for
symmetric local Dirichlet spaces}, J.~Theoret.\ Probab.\ \textbf{27} (2014),
1178--1212; arXiv:1204.1926v3.

\bibitem{Ham82}
R.~S.~Hamilton, \emph{Three-manifolds with positive Ricci curvature},
J.~Differential Geom.\ \textbf{17} (1982), 255--306.

\bibitem{HZ}
T.~Hao and J.~Zhu, \emph{A counterexample to Yau's conjectured asymptotic
scalar-curvature integral bound}, arXiv:2609.06533v1.

\bibitem{Hu}
Q.~Hu, \emph{Scalar curvature integrals on geodesic balls},
arXiv:2610.29596v2.

\bibitem{Huang}
H.~Huang, \emph{The Cauchy problem for fully nonlinear parabolic systems on
manifolds}, arXiv:1506.05030v8.

\bibitem{JL}
W.~Jiang and G.~Liu, \emph{An $L^1$ bound for Ricci curvature on K\"ahler
manifolds}, arXiv:2610.28142v1.

\bibitem{JN21}
W.~Jiang and A.~Naber, \emph{$L^2$ curvature bounds on manifolds with bounded
Ricci curvature}, Ann.\ of Math.\ (2) \textbf{193} (2021), 107--222;
arXiv:1605.05583v2.

\bibitem{LS}
G.~Liu and G.~Sz\'ekelyhidi, \emph{Gromov--Hausdorff limits of K\"ahler
manifolds with Ricci curvature bounded below}, arXiv:1804.08567v2 (published in
Geom.\ Funct.\ Anal.\ \textbf{32} (2022), 236--279).

\bibitem{LW}
P.~Lu and Y.~K.~Wang, \emph{Ancient solutions on bundles with non-abelian
structural group}, Comm.\ Anal.\ Geom.\ \textbf{28} (2020), 141--187;
arXiv:1610.07706v1.

\bibitem{MMU}
C.~Mantegazza, G.~Mascellani and G.~Uraltsev, \emph{On the distributional
Hessian of the distance function}, Pacific J.\ Math.\ \textbf{270} (2014),
151--166; arXiv:1303.1421v2.

\bibitem{Mao}
J.~Mao, \emph{Eigenvalue inequalities for the $p$-Laplacian on a Riemannian
manifold and estimates for the heat kernel}, J.\ Math.\ Pures Appl.\ (9)
\textbf{101} (2014), 372--393; arXiv:1211.6416v3.

\bibitem{MT}
A.~D.~McLeod and P.~M.~Topping, \emph{Global regularity of three-dimensional
Ricci limit spaces}, Trans.\ Amer.\ Math.\ Soc.\ Ser.~B \textbf{9} (2022),
345--370; arXiv:1803.00414v2.

\bibitem{Naber}
A.~Naber, \emph{Conjectures and open questions on the structure and regularity
of spaces with lower Ricci curvature bounds}, SIGMA Symmetry Integrability
Geom.\ Methods Appl.\ \textbf{16} (2020), Paper No.~104, 8~pp.;
arXiv:2010.10031v2.

\bibitem{Pet}
A.~Petrunin, \emph{An upper bound for the curvature integral}, St.\ Petersburg
Math.\ J.\ \textbf{20} (2009), no.~2, 255--265.

\bibitem{ST}
M.~Simon and P.~M.~Topping, \emph{Local control on the geometry in 3D Ricci
flow}, J.~Differential Geom.\ \textbf{122} (2022), 467--518;
arXiv:1611.06137v2.

\bibitem{Xu}
G.~Xu, \emph{Integral of scalar curvature under volume collapse},
arXiv:2609.10160v1.

\end{thebibliography}
\end{document}